\documentclass[12pt]{amsart}
\usepackage[T1]{fontenc}
\usepackage{lmodern}
\usepackage{amssymb,mathtools,microtype}
\usepackage{graphicx,tikz}
\usetikzlibrary{arrows.meta,calc}
\usepackage{enumitem,needspace}
\usepackage[letterpaper,textwidth=6.2in,textheight=8.6in,centering]{geometry}
\usepackage[hidelinks,unicode,bookmarksnumbered,pdfdisplaydoctitle]{hyperref}
\usepackage{bookmark}
\numberwithin{equation}{section}
\theoremstyle{plain}
\newtheorem{theorem}{Theorem}[section]
\newtheorem{corollary}[theorem]{Corollary}
\newtheorem{proposition}[theorem]{Proposition}
\newtheorem{lemma}[theorem]{Lemma}

\theoremstyle{definition}

\theoremstyle{remark}

\allowdisplaybreaks[2]
\AddToHook{env/theorem/before}{\Needspace{6\baselineskip}}
\AddToHook{env/lemma/before}{\Needspace{5\baselineskip}}
\AddToHook{env/proposition/before}{\ifnum\value{section}=4\relax\Needspace{14\baselineskip}\else\Needspace{5\baselineskip}\fi}
\AddToHook{env/corollary/before}{\Needspace{5\baselineskip}}
\AddToHook{env/definition/before}{\Needspace{4\baselineskip}}

\setlist[enumerate]{label=\textup{(\arabic*)},leftmargin=*,itemsep=0.25\baselineskip}
\bookmarksetup{depth=2}
\newcommand{\R}{\mathbb R}
\newcommand{\Z}{\mathbb Z}
\newcommand{\C}{\mathbb C}
\newcommand{\Hh}{\mathcal H}
\newcommand{\dd}{\,\mathrm d}
\newcommand{\ii}{\mathrm i}
\DeclareMathOperator{\ind}{ind}
\DeclareMathOperator{\dist}{dist}

\DeclareMathOperator{\supp}{supp}

\definecolor{ink}{HTML}{15394B}
\definecolor{teal}{HTML}{006D70}
\definecolor{dim}{HTML}{506773}
\definecolor{aux}{HTML}{9DB5BB}
\definecolor{rust}{HTML}{AC492B}
\definecolor{blue}{HTML}{3757A2}
\tikzset{std/.style={>=Stealth,line cap=round,line join=round,every node/.style={font=\small}},
  one/.style={teal,line width=1.15pt},two/.style={blue,line width=1.1pt},
  three/.style={rust,line width=1pt}}

\title[Collision-free mountain passes]{collision-free mountain passes in the spatial $N$-body problem}
\author[Z. Meng]{Zijian Meng}
\address{School of Mathematics, Shandong University, Jinan 250100,
Shandong, People's Republic of China}
\email{zjmeng@mail.sdu.edu.cn}
\date{}
\hypersetup{
  pdftitle={Collision-free mountain passes in the spatial N-body problem},
  pdfauthor={Zijian Meng},
  pdfkeywords={N-body problem, mountain pass theorem, collision avoidance, action sublevels, Morse index, relative choreographies}}

\begin{document}

\begin{abstract}
We prove a mountain-pass analogue of Marchal's lemma for the
$N$-body problem in dimension $d\ge3$ with pair potentials
$a_{ij}|q_i-q_j|^{-\alpha}$, where $0<\alpha<2$ and $\alpha\le d-2$,
under fixed collision-free endpoints or twisted periodic boundary
conditions. Let $O_b$ denote the set of collision-free trajectories
of action less than $b$. For every collision trajectory $X$ of
finite action $c$, each $H^1$ neighborhood $W$ of $X$ meets $O_c$
and contains a neighborhood $B$ of $X$ such that any two points
of $B\cap O_b$ can be joined in $W\cap O_b$ for all $b$ near $c$.
As a consequence, the mountain-pass level is attained by a
collision-free saddle of Morse index at most one whenever the
mountain-pass inequality is strict and there exists an $H^1$-bounded
minimizing sequence of paths. In the proof, a Morse index estimate
rules out limiting clusters of three or more bodies,
while a separation property of mountain-pass points excludes a
single binary collision, which index estimates alone allow in the
spatial Newtonian problem.
As an application, for every odd $N \ge 3$ and
$0 < \alpha \le 1$, we obtain equal-mass collision-free relative
choreographies at angular velocities near $N/2$ distinct from all relative
equilibria.
\end{abstract}

\maketitle

\tableofcontents

\section{Introduction and main results}\label{sec:intro}

Prescribe two collision-free configurations of $N$ bodies in
$\R^3$ and a time $T>0$ for the passage from one to the other.
Let $m_i$ and $q_i(t)$ denote the mass and position of the $i$th
body. In units where the gravitational constant is one, we seek
a solution of
\[
 \ddot q_i=\sum_{j\ne i}m_j\,\frac{q_j-q_i}{|q_j-q_i|^3},
 \qquad i=1,\ldots,N .
\]
One way to find such a motion is to minimize the action
\[
 A_{\mathrm N}(q)=\int_0^T\left(
 \frac12\sum_{i=1}^N m_i|\dot q_i|^2+
 \sum_{1\le i<j\le N}\frac{m_im_j}{|q_i-q_j|}\right)\dd t
\]
over all $H^1$ trajectories with the prescribed endpoints. The
direct method gives a minimizer, and the first variation gives
Newton's equations on every interval free of collisions.

Under Gordon's strong force condition~\cite{GS},
a trajectory starting at a regular configuration incurs infinite
action on reaching a singularity. For the Newtonian potential
both terms in the action can remain integrable through a collision.
Marchal's lemma~\cite{Ch,M} rules out interior collisions on a
minimizer. The idea is to displace the bodies near a collision and
average the change in action over the directions of displacement.
A negative average gives a competitor of lower action with the
same endpoints.

For periodic motions, the class in which one minimizes determines
which deformations are available. Gordon~\cite{GK} proved that
the planar Kepler ellipses of a given period minimize the action
among loops of that period and winding number one. For equal
masses, minimization under symmetry constraints led Chenciner and
Montgomery~\cite{CM} to the three-body figure eight and Chenciner
and Venturelli~\cite{CV} to the four-body hip-hop orbit. Ferrario
and Terracini~\cite{FT} gave conditions on the symmetry group
that allow local deformations excluding collisions for homogeneous
potentials. Barutello, Ferrario and Terracini~\cite{BFT} treated
more general singular sets and time-dependent potentials.
Chen and Yu~\cite{CY} proved a version of Marchal's lemma for the
restricted $(N+1)$-body problem with collision-free primaries.

Suppose we have found two distinct collision-free local minima.
To seek a third solution by the mountain-pass method of Ambrosetti
and Rabinowitz~\cite{AR}, we join the minima by a continuous path
of collision-free trajectories. Its height is
the largest action along the path. The infimum of these heights
is the mountain-pass value.

As the heights approach their infimum, the paths may come
arbitrarily close to a trajectory $X$ with a collision and finite
action $c$. Suppose we cut out a segment of such a path near $X$.
The path itself prescribes the two ends $p$ and $q$ of the
replacement. If $A_{\mathrm N}(p),A_{\mathrm N}(q)<c$, we want
to join $p$ to $q$ near $X$ through collision-free trajectories
of action strictly less than $c$.

Our first theorem gives such a connection for every collision
trajectory of finite action, even when the collision times
accumulate. We treat fixed endpoints and twisted periodic
boundary conditions.

Fix $N\ge2$, $T>0$, masses $m_i>0$ and coefficients $a_{ij}=a_{ji}>0$
for $i\ne j$. Unless otherwise stated, we assume
\begin{equation}\label{range}
 d\ge3,\qquad 0<\alpha<2,\qquad \alpha\le d-2 .
\end{equation}
The Newtonian potential in three dimensions lies at the endpoint
$\alpha=d-2$. For $d\ge4$ the range covers all $0<\alpha<2$.

We work either in the full configuration space $E=(\R^d)^N$
or in the center-of-mass subspace $E=\{q:\sum_i m_i q_i=0\}$.
The mass inner product and its norm are
\[
 \langle p,q\rangle_m=\sum_{i=1}^N m_i p_i\cdot q_i,\qquad
 |q|_m^2=\langle q,q\rangle_m.
\]
Let $V\in C^\infty(\R\times E,\R)$ be an external potential
bounded below. We normalize it by adding a constant so that $V\ge0$.
For $q\in H^1([0,T],E)$ define
\begin{equation}\label{action}
\begin{aligned}
 A(q)&=A_0(q)+\int_0^T V(t,q(t))\dd t,\\
 A_0(q)&=K(q)+U(q)
  =\int_0^T\left(\frac12|\dot q|_m^2+
       \sum_{1\le i<j\le N}\frac{a_{ij}}{|q_i-q_j|^\alpha}\right)\dd t .
\end{aligned}
\end{equation}
We allow $A(q)=+\infty$ and identify each trajectory with its
continuous representative. The boundary conditions determine
the space $\Hh$ of admissible trajectories.
\begin{enumerate}[label=(\roman*)]
\item \emph{Fixed endpoints.} For collision-free configurations
$P,Q\in E$, take the affine space
\[
 \Hh=\{q\in H^1([0,T],E):q(0)=P,\ q(T)=Q\}.
\]
\item \emph{Twisted periodic boundary conditions.}
Let $R\in O(d)$ and let $\sigma$ be a permutation satisfying
$m_{\sigma(i)}=m_i$ and $a_{\sigma(i)\sigma(j)}=a_{ij}$.
Define the mass isometry $g$ by $(gq)_i=Rq_{\sigma(i)}$.
Assume $V(t+T,gq)=V(t,q)$ and take
\[
 \Hh=\{q\in H^1([0,T],E):q(T)=gq(0)\}.
\]
Ordinary periodic boundary conditions correspond to $g=I$.
\end{enumerate}
We use the mass norm in $L^2_m$ and $H^1$ and write
$\|q\|_\infty=\max_{[0,T]}|q(t)|_m$. The collision-free set and
its strict action sublevels are
\[
 \Omega=\{q\in\Hh:q_i(t)\ne q_j(t)\ \text{for all }t\in[0,T],\ i<j\},
 \qquad O_b=\{q\in\Omega:A(q)<b\}.
\]
A \emph{trajectory} is an element of $\Hh$. A \emph{path} is an
$H^1$-continuous family of trajectories, even when we use uniform
neighborhoods to specify its endpoints.

\begin{theorem}\label{thm:local}%
\bookmark[level=2,dest=theorem.\thetheorem]{Theorem \thetheorem. Local sublevels at a collision}
Assume \eqref{range}. Let $X\in\Hh\setminus\Omega$ and $c=A(X)<\infty$.
\begin{enumerate}
\item Every $H^1$ neighborhood of $X$ meets $O_c$.
\item Let $W$ be an open $H^1$ neighborhood of $X$. There exist an
open $H^1$ neighborhood $B$ of $X$ contained in $W$ and a number
$\eta>0$ such that, for every $b$ with $|b-c|<\eta$, any two points
of $B\cap O_b$ can be joined in $W\cap O_b$.
\end{enumerate}
\end{theorem}

In particular, at most one path component of $O_c$ can accumulate at
$X$. The neighborhood $B$ in part~(2) works for a whole interval of
levels. Corollary~\ref{cor:replace} uses this uniformity to control
the height of a replacement by its endpoint values. After shrinking
$B$ and $\eta$, take distinct $p,q\in B\cap\Omega$ with
$\max\{A(p),A(q)\}<c+\eta$. We can join them in $W\cap\Omega$ by
a path whose interior lies strictly below the larger endpoint
value. Appendix~\ref{app:plane} shows how this connection fails in
the planar Kepler problem.

Since a local replacement may change the homotopy class of a path,
we take all paths in $\Omega$ joining the given endpoints.
For $q_-,q_+\in\Omega$ set
\begin{equation}\label{passlevel}
 \Gamma=\{\gamma\in C([0,1],\Omega):\gamma(0)=q_-,\ \gamma(1)=q_+\},
 \qquad
 c_*=\inf_{\gamma\in\Gamma}\max_{s\in[0,1]} A(\gamma(s)).
\end{equation}
The action is smooth on $\Omega$. The Morse index $\ind^-(u)$ of
a critical point $u$ is the supremum of the dimensions of the
subspaces of $T_u\Hh$ on which $D^2A(u)$ is negative definite.

\begin{theorem}\label{thm:pass}%
\bookmark[level=2,dest=theorem.\thetheorem]{Theorem \thetheorem. A collision-free mountain pass}
Assume \eqref{range} and $\Gamma\ne\varnothing$. Suppose that
\[
                 c_*>\max\{A(q_-),A(q_+)\}
\]
and that there are paths $\gamma_n\in\Gamma$ with
\[
 \max_s A(\gamma_n(s))\longrightarrow c_*,
 \qquad \sup_{n,s}\|\gamma_n(s)\|_{H^1}<\infty .
\]
Then there exists $u\in\Omega$ such that
\[
        A(u)=c_*,\qquad DA(u)=0,\qquad \ind^-(u)\le1 .
\]
In every $H^1$ neighborhood of $u$, the action on $\Omega$ takes
values both above and below $c_*$. For every
$v\in T_u\Hh$ with $D^2A(u)[v,v]<0$, the two points $u\pm sv$ lie
in different path components of $O_{c_*}$ for all sufficiently
small $s>0$.
\end{theorem}

The last assertion concerns the \emph{entire} strict sublevel.
A path joining the two sides of a negative direction must reach
at least the value $c_*$, however far it travels from $u$.
If $u$ is nondegenerate, its Morse index is one. By compactness of
$H^1\hookrightarrow L^2_m$, the Hessian in the $H^1$ metric is the
identity plus a compact self-adjoint operator. At index zero,
nondegeneracy would imply uniform positivity and hence a strict
local minimum.

The path class $\Gamma$ is nonempty for $d\ge3$
(Proposition~\ref{prop:path}). With fixed endpoints, a bound on
the action controls the $H^1$ norm through the kinetic energy.
For twisted paths we have the same control whenever $g-I$ is
invertible on $E$, since
\begin{equation}\label{gcontrol}
 |q(0)|_m\le \|(g-I)^{-1}\|\, |q(T)-q(0)|_m
       \le \|(g-I)^{-1}\|\sqrt T\,\|\dot q\|_{L^2_m}.
\end{equation}
For ordinary periodic paths the mean position requires separate control.

In our application the endpoints belong to two disjoint compact
connected manifolds $M_-,M_+$ of local minima. The action is constant
on each manifold. If the Hessian is uniformly positive in the normal
directions, Taylor's formula in a small tube about each manifold gives
\[
 A(q)\ge A(M_\pm)+k_\pm\dist_{H^1}(q,M_\pm)^2,\qquad k_\pm>0.
\]
Every path from $M_-$ to $M_+$ crosses both tube boundaries,
so the mountain-pass inequality is strict.

A critical point in $\Omega$ solves the equations of motion
\[
 \ddot u(t)=\nabla_m\left(
     \sum_{i<j}\frac{a_{ij}}{|u_i(t)-u_j(t)|^\alpha}+V(t,u(t))\right).
\]
Here $\nabla_m$ is the gradient in $E$ for the mass inner product.
In the center-of-mass frame this includes the orthogonal projection
onto $E$ in that metric. For twisted paths, integration by parts
gives $\dot u(T)=g\dot u(0)$, so the rule $u(t+T)=gu(t)$ extends
the solution to the real line. If $g^k=I$, the extended solution
has period $kT$.

The proof of Theorem~\ref{thm:local} starts with two levels
$A(X)<B_1<B_2$. Lemma~\ref{lem:bridge} joins nearby collision-free
trajectories of action at most $B_1$ by a path of height less than
$B_2$. We cover the collision times by short intervals and replace
a growing initial segment of each by a perturbed chord. Since the
perturbation vanishes at both ends, the kinetic cross term is zero.
This controls the cost even when kinetic energy concentrates.
The neighborhood may shrink as $B_2$ decreases to $B_1$.

To keep the same strict bound along the whole path, we use a
mountain pass between the nearby trajectories themselves. Suppose they
cannot be joined below the prescribed level in a given neighborhood
of $X$. A penalty
confines the sublevel to the neighborhood while leaving both
endpoint actions unchanged. This gives a strict mountain-pass
inequality that persists under sufficiently small regularizations
(Lemma~\ref{lem:compare}). The main difficulty is to keep the
resulting critical points uniformly away from collisions.

One can often detect a collision by its contribution to the Morse
index. Bahri and Rabinowitz~\cite{BR} obtained generalized periodic
solutions of three-body type by adding a strong force term and
letting its coefficient tend to zero. Tanaka~\cite{Tan} estimated
the number of negative directions contributed by a close approach
to a single singularity. In high dimensions Riahi~\cite{Riahi}
also counted collisions of three or more bodies
(see Moulahi~\cite[Theorem~2.1]{Moulahi}).

For weak critical points of the homogeneous $N$-body action
obtained by adding an inverse-square term, Yu~\cite[Theorem~1.2]{Yu}
proved
\[
 (d-2)i(\alpha) B\le m_w^-,
 \qquad i(\alpha)=\max\{j\in\Z:j<2/(2-\alpha)\}.
\]
Here $m_w^-$ is the weak Morse index and $B$ counts interior
binary collisions, with simultaneous collisions at different
locations counted separately. In the spatial Newtonian problem
this gives $B\le m_w^-$. An index bound of one still allows
a single binary collision.

Hu, Portaluri and Wu~\cite[Theorem~C]{HPW} showed that in the
Newtonian case one can add to $(d-2)B$ the index carried by
variations supported away from collisions. For $m_w^-\le1$,
one negative direction away from collisions would therefore
exclude a binary collision. The difficulty is that the only
negative direction may concentrate at the collision itself.
For the spatial $N$-centre problem Boscaggin, Dambrosio and
Terracini~\cite{BDT} used the distinct asymptotic directions of a
scattering orbit to rule out a single Newtonian collision.

When only one negative direction is available, we use both sides
of it. Drawing on the work of Hofer~\cite{Hofer}, Pucci and
Serrin~\cite{PS}, and Ghoussoub and Preiss~\cite{GP} on the critical
set at a pass, we select a critical point on the boundary of the
component containing the first endpoint. Along every $C^2$ curve
through this point with negative second variation, the two
descending arcs lie in different path components of the strict
sublevel (Lemma~\ref{lem:selection}).

Proposition~\ref{prop:separation} turns separation into a uniform
lower bound on the mutual distances. Suppose the least distance
tends to zero with the parameter $\varepsilon$ in the kernel
$(|z|^2+\varepsilon^2)^{-\alpha/2}$. At closest approach we
rescale by the larger of this distance and $\varepsilon$. The
bodies that stay at bounded distance from the closest pair form
a cluster with a limiting motion defined on the whole real line.
For each fixed finite-dimensional space of compactly supported
variations preserving the center of mass, the rescaled action
differences converge in $C^2$ near zero (Lemma~\ref{lem:rescale}).
A negative plane for the cluster would therefore give one for
the approximating problem. Hence the cluster has index at most one.

This bound excludes clusters of three or more bodies. Much of
the work on the index of colliding solutions relates it to the
spectrum at a limiting central configuration~\cite{BHPT,BS,HOY,HPW}.
We test the second variation directly along the cluster motion
(Lemma~\ref{lem:trace}). We move two bodies within a subspace
of codimension at most one on which the second variation is
nonnegative. The directions are chosen so that the contributions
of each pair sum to a nonnegative multiple of the Laplacian of
its potential. For $\alpha\le d-2$ this Laplacian is
nonpositive. A mixed variation involving a third body gives a
contradiction even when all the Laplacians vanish.

A binary cluster with zero angular momentum has a negative
plane spanned by two transverse variations. For nonzero angular
momentum we use separation. We rotate a segment of the relative
orbit, keeping its endpoints fixed
(Lemma~\ref{lem:binary}). Rotation preserves the action and
creates a corner at each end. The velocity jump at one corner
gives a direction of descent for every nontrivial rotation.
As the angle runs through a full turn, the perturbed arcs trace
a loop in a two-dimensional affine space. The same $C^2$ estimate
that gave the index bound transfers the loop to the approximating
problem. There it joins the two descending arcs below the critical
value, contradicting separation.

In Section~\ref{sec:local} we first minimize with an $L^2$ penalty
as in Barutello, Ferrario and Terracini~\cite{BFT}. The distance
bound gives collision-free trajectories approaching $X$ from
below its action level. For the local pass we choose
penalties tending to $\Lambda\|q-X\|_{L^2_m}^2$. Sard's
theorem~\cite{Sard}, applied in the space of initial data and
penalty coefficients, lets us choose $\Lambda$ so that the limiting
functional has no collision-free critical point at the prescribed
level. Failure of the connection would produce just such a point.

Let $\gamma_n$ be a minimizing sequence as in
Theorem~\ref{thm:pass}. All uniform limits of
$\gamma_{n_j}(s_j)$ with $n_j\to\infty$ form a compact connected
set containing both endpoints.
Since the action can drop in the limit, we need the connection
at level $c_*$ even near a collision $X$ with $A(X)<c_*$.
Proposition~\ref{prop:uniform} gives it at every $h\ge A(X)$.
We then find the saddle on the boundary of the component of
$O_{c_*}$ containing $q_-$.

\Needspace{12\baselineskip}
Relative choreographies provide a natural application of the twisted
boundary condition. In a choreography
the bodies follow one another along the same closed curve at
equal time intervals. The figure eight and the uniformly rotating
regular $N$-gon are examples. For equal masses, Barutello and
Terracini~\cite{BT} proved that the regular polygon minimizes the
action under the simple choreography constraint in the inertial
frame.

A \emph{relative choreography} is a choreography in a uniformly
rotating frame. Take the period in this frame to be $2\pi$ and its
angular velocity to be $-\omega e_3$. The positions have the form
\[
 q_j(t)=q(t+2\pi j/N),\qquad j=0,\ldots,N-1,
\]
for a single $2\pi$-periodic curve $q$. In the inertial frame a
time shift of $2\pi/N$ acts by a cyclic permutation and a rotation
through $-2\pi\omega/N$, the twist in Theorem~\ref{thm:pass}.

Relative choreographies arise in bifurcations from the figure
eight~\cite{CFM} and in vertical Lyapunov families issuing from
regular polygons~\cite{CF}. A variational approach starts with
the circles $q(t)=r(\cos lt,\sin lt,0)$. For $l$ coprime to $N$
the bodies form a regular polygon. At suitable angular velocities
two such motions of consecutive winding numbers are local minima
modulo rotations.

For three bodies at $\omega=3/2$, Arioli, Barutello and
Terracini~\cite{ABT} obtained a mountain-pass point, possibly with
collisions, between the circles of winding numbers one and two.
They also established a branch of solutions by a computer-assisted
proof and left open whether the minimax solution belongs to this
branch. Shibayama~\cite[\S5]{Sh} studied a pass between polygonal
motions with dihedral symmetry.

For odd $N$, Sakaguchi~\cite[Theorem~1.7 and Remark~1.8]{S}
obtained a generalized Newtonian solution by a mountain pass
between adjacent polygonal minima. His index estimate allows at
most one binary collision per fundamental interval and leaves
open the possibility of larger colliding clusters. For $N=3$
and $N=5$ he excluded collisions in certain frequency ranges by
constructing paths of height below a lower bound for the action
of collision orbits~\cite[Theorems~1.9 and~1.10]{S}. For general
odd $N$ he proposed a mountain-pass version of Marchal's
lemma~\cite[\S5]{S}.

We take the winding numbers $(N-1)/2$ and $(N+1)/2$. At
$\omega=N/2$ the two polygons rotate in opposite directions with
the same angular speed in the inertial frame. One estimate on the
chords of the polygon controls both the vertical variations and
the pairs of horizontal Fourier modes coupled by the Hessian.
It gives two local minima modulo rotations for $\omega$ near
$N/2$ (Lemma~\ref{lem:hessian}). The saddle lies above both
minima. All other relative equilibria in this space have a
two-dimensional subspace of negative vertical variations, so
the index bound excludes them.

\begin{theorem}\label{thm:choreo}%
\bookmark[level=2,dest=theorem.\thetheorem]{Theorem \thetheorem. Relative choreographies}
Let $N\ge3$ be odd, $d=3$, $m_i=a_{ij}=1$, $V=0$ and $0<\alpha\le1$.
For every $\omega$ in some open interval about $N/2$ there exists
a collision-free relative choreography in the center-of-mass frame
distinct from every relative equilibrium. In the space of relative
choreographies of period $2\pi$ in the rotating frame, it is a
mountain-pass saddle of Morse index at most one. At $\omega=N/2$,
after relabeling, the bodies follow one another at intervals of
$4\pi/N$ along a common $4\pi$-periodic curve in the inertial frame.
\end{theorem}

In the Newtonian case $c_*$ agrees with Sakaguchi's level $c^0$
wherever both constructions apply. The action is constant along
each phase circle, so fixing one representative on each circle
leaves the minimax value unchanged~\cite[Proposition~2.13]{S}.

\section{Paths between collision-free trajectories}\label{sec:bridge}

\begin{lemma}\label{lem:compact}%
\bookmark[level=2,dest=theorem.\thetheorem]{Lemma \thetheorem. Strong convergence at a fixed action level}
Let $Y_n,X\in\Hh$. If $Y_n\to X$ in $L^2_m$ and
\[
                  \limsup_{n\to\infty} A(Y_n)\le A(X)<\infty,
\]
then $Y_n\to X$ strongly in $H^1$ and $A(Y_n)\to A(X)$.
\end{lemma}

\begin{proof}
Since $K(Y_n)\le A(Y_n)$ and $Y_n\to X$ in $L^2_m$, the sequence
is bounded in $H^1$. The compact embedding into $C^0$ and uniqueness
of the $L^2_m$ limit give $Y_n\to X$ uniformly and weakly in $H^1$.
By weak lower semicontinuity of $K$ and Fatou's lemma,
\[
 K(X)\le\liminf_n K(Y_n)\le\limsup_n K(Y_n)
 \le A(X)-\liminf_n (A-K)(Y_n)\le K(X).
\]
Convergence of the norms now gives $\dot Y_n\to\dot X$ strongly
in $L^2_m$. Lower semicontinuity of $A$ yields $A(Y_n)\to A(X)$.
\end{proof}

Near a trajectory of finite action we can join collision-free
trajectories if we allow an arbitrarily small increase in the action
bound. To accommodate both the external potential and the penalties
used below, write $F=A_0+G$, where $A_0=K+U$ as in \eqref{action}
and $G\colon\Hh\to\R$ is continuous in the uniform topology.

\begin{lemma}\label{lem:bridge}%
\bookmark[level=2,dest=theorem.\thetheorem]{Lemma \thetheorem. Short collision-free paths}
Assume $d\ge3$ and $0<\alpha<2$. Fix $X\in\Hh$ and levels
$F(X)<B_1<B_2$.
\begin{enumerate}
\item There are $X_n\in\Omega$ such that $X_n\to X$ strongly in $H^1$
and $F(X_n)\to F(X)$.
\item For every $\rho>0$ there is a uniform neighborhood $\mathcal V$
of $X$ such that any two points of
$\mathcal V\cap\Omega\cap\{F\le B_1\}$ can be joined by an
$H^1$-continuous path in
\[
       \Omega\cap\{F<B_2\}\cap\{q:\|q-X\|_\infty<\rho\}.
\]
\end{enumerate}
\end{lemma}

\begin{proof}
It suffices to prove the lemma for $G=0$. Indeed, choose
$0<2\eta<B_2-B_1$ and a uniform ball about $X$ of radius less than
$\rho$ on which $|G-G(X)|<\eta$. Apply the lemma for $A_0$ inside
this ball with levels $B_1-G(X)+\eta$ and $B_2-G(X)-\eta$.
If $X\in\Omega$, take $X_n=X$ and join each nearby trajectory to
$X$ by straight interpolation. Convexity of $K$ and continuity of
$U$ in the uniform topology at $X$ give the required bound.

Suppose $X$ has a collision. We shall join each nearby
$Y\in\Omega$ of action at most $B_1$ to a common collision-free
approximation of $X$.

The collision times form a compact null set. In the twisted case
we may shift the basic interval to have collision-free endpoints,
preserving $A_0$ and both distances. Write it again as $[0,T]$. Given $\zeta>0$, cover the
collision times by the interiors of finitely many disjoint closed
intervals $I=[a,b]\subset(0,T)$, each containing a collision, with
$\sum_I A_{0,I}(X)<\zeta$. Here the subscript $I$ restricts integration
to $I$. Such intervals are obtained by merging a finite cover inside
an open set of action less than $\zeta$.

Put $\gamma=2/(2+\alpha)$ and $\beta=2\gamma-1=1-\alpha\gamma>0$.
On each $I$ the action controls $L^\beta$, where $L=b-a$. Indeed,
if $K_I(X)<L^\beta$, a pair colliding in $I$ stays within
$C\sqrt{LK_I(X)}\le CL^\gamma$ throughout $I$, giving
$U_I(X)\ge cL^\beta$. Thus
\begin{equation}\label{br:cover}
                 \sum_I \bigl(K_I(X)+L^\beta\bigr)\le C\zeta .
\end{equation}
The constant is independent of the cover.

Fix $Y\in\Omega$ with $\|Y-X\|_\infty<\delta$. On each $I$ let
$P=Y(a)$, $Q=Y(a+h)$ and $I_h=[a,a+h]$ for $0<h\le L$. Set
\[
 D_h=\sqrt{2hK_{I_h}(X)}+h^\gamma,\qquad
 \varphi(u)=\min\{u,1-u\}^{\gamma},\qquad
 b_i=i-\frac{\sum_j j m_j}{\sum_j m_j}.
\]
For a unit vector $v(h)$ to be chosen, replace $Y$ on $I_h$ by
\begin{equation}\label{br:arc}
 Z_h(a+hu)=(1-u)P+uQ+C_0 D_h\varphi(u)(b_i v(h))_{i=1}^N,
 \qquad 0\le u\le1 .
\end{equation}
Since $\sum_i m_i b_i=0$, the displacement preserves the center
of mass. For $i<j$ we have $b_i-b_j=i-j<0$, so the directions
to avoid are those of $P_i-P_j$ and $Q_i-Q_j$. We need $v(h)$
to vary continuously with $h$ and to end at a direction $v_I$
independent of $Y$.

There are $M=N(N-1)$ forbidden directions, counted with multiplicity.
On a fixed two-sphere in $S^{d-1}$ choose $2M+1$ great circles,
no three through a point. By compactness there is a $\theta>0$
such that each point of $S^{d-1}$ lies within angular distance
$4\theta$ of at most two circles. Hence at least one entire circle
stays more than $4\theta$ from all the forbidden directions.

Choose such a circle for the endpoints $X(a),X(b)$ and fix $v_I$
on it. For $\delta$ small the angular separation remains at least
$3\theta$ as $Y(a),Y(b)$ move linearly to $X(a),X(b)$. To choose
$v(h)$ for the moving chord, subdivide $[0,L]$ so that each forbidden
direction moves by less than $\theta$ on each piece. Select a circle
as above at the right endpoint of each piece, using the prescribed
circle on the last one. Consecutive circles intersect because they
lie on the same two-sphere. At each division point take $v(h)$ in
the intersection and join successive choices along the circles,
ending at $v(L)=v_I$. This keeps $v(h)$ at angular distance at least
$\theta$ from every forbidden direction.

Suppose first that $D_h\ge\delta$. Then
$|P-Q|_m\le2\delta+D_h\le3D_h$. On the first half of the arc
the relative position of bodies $i<j$ is
\[
 P_{ij}-C_0D_h(j-i)u^\gamma v(h)+u(Q_{ij}-P_{ij}),
 \qquad P_{ij}=P_i-P_j,\quad Q_{ij}=Q_i-Q_j .
\]
By the cosine rule the sum of the first two terms has norm at
least $C_0\sin(\theta/2)D_h u^\gamma$. The last term has
norm at most $CD_hu\le CD_hu^\gamma$. Measuring from $Q$ gives the
same bounds on the other half with $1-u$ in place of $u$. Choose
$C_0$ independently of the cover so that every mutual distance is
at least $D_h\varphi(u)$.

If $D_h<\delta$, the entire arc lies within $C\delta$ of $X(a)$.
All the finitely many configurations $X(a)$ are collision-free, so
we can take $\delta$ small enough that every mutual distance on
such an arc exceeds $\delta$. In both cases $Z_h$ is collision-free,
and integration gives $U_{I_h}(Z_h)\le ChD_h^{-\alpha}\le Ch^\beta$
since $\alpha\gamma<1$.

Since $\gamma>1/2$, we have $\varphi\in H^1_0(0,1)$. The chord
has constant velocity and $\int_0^1\varphi'\dd u=0$, so the kinetic
cross term vanishes. Thus
\[
 K_{I_h}(Z_h)=\frac{|Q-P|_m^2}{2h}
       +\frac{C_0^2D_h^2}{2h}\sum_i m_i b_i^2\int_0^1|\varphi'|^2\dd u
 \le K_{I_h}(Y)+C\bigl(K_{I_h}(X)+h^\beta\bigr).
\]
Starting from $Y$, let $h=sL$ on all intervals simultaneously,
$0\le s\le1$. For $s>0$ the chord velocity
$(Q-P)\mathbf 1_{I_h}/h$ and the restriction of $\dot Y$ to the
rest of $I$ vary continuously in $L^2$. For the displacement
velocity use continuity of dilations in $L^2$ applied to the zero
extension of $\varphi'$. As $s\downarrow0$ the kinetic
energies of both the removed and the inserted arcs tend to zero.
The fixed endpoints then give $H^1$ continuity.
By \eqref{br:cover} the action is at most $A_0(Y)+C\zeta$ and the
uniform distance to $X$ is at most $\delta+C\max_I D_L$.

To complete the path, put $Y_\sigma=(1-\sigma)Y+\sigma X$ for
$0\le\sigma\le1$. Use $Y_\sigma$ outside the intervals and
\eqref{br:arc} on each $I$, with $h=L$, direction $v_I$ and
endpoints $Y_\sigma(a),Y_\sigma(b)$. This path is affine in $\sigma$
and starts where the first path ends. Take $\delta<\min_I D_L$.
On each $I$ the preceding estimates apply with $K_I(Y_\sigma)$
in the kinetic bound. On the complement of the open intervals
the mutual distances stay bounded away from zero and the potential
converges uniformly to that of $X$ as $\delta\to0$. Convexity of
$K$ therefore gives the action bound
\[
 (1-\sigma)A_0(Y)+\sigma A_0(X)+C\zeta+o_\delta(1).
\]
By \eqref{br:cover}, $\max_I D_L\to0$ as $\zeta\downarrow0$.
Choosing $\zeta$ small and then $\delta$ small keeps the whole
path within distance $\rho$ of $X$ and below $B_2$ whenever
$A_0(Y)\le B_1$.

We can construct the common endpoint $X_\zeta$ at $\sigma=1$
directly from $X$. On each $I$ use \eqref{br:arc} with $h=L$,
$P=X(a)$, $Q=X(b)$ and $v(L)=v_I$, and keep $X$ elsewhere.
The estimates above give $X_\zeta\in\Omega$,
$\|X_\zeta-X\|_\infty\to0$ and $A_0(X_\zeta)\le A_0(X)+C\zeta$.
Lemma~\ref{lem:compact} with $V=0$ gives part~(1). Joining the two
given trajectories through $X_\zeta$ gives part~(2).
\end{proof}

With no restriction on the action, a small perturbation of the
straight interpolation suffices.

\begin{proposition}\label{prop:path}%
\bookmark[level=2,dest=theorem.\thetheorem]{Proposition \thetheorem. Path connectedness}
For $d\ge3$ the collision-free set $\Omega$ is path connected under
either boundary condition of Section~\ref{sec:intro}.
\end{proposition}

\begin{proof}
For $q_-,q_+\in\Omega$ we seek a perturbation of the form
$r_s=(1-s)q_-+sq_++s(1-s)H$ that avoids collisions at $t=0,T$.
Write $r_{ij}=r_i-r_j$ and let $B(v)=(b_iv)_{i=1}^N\in E$, with
$b_i$ as in the proof of Lemma~\ref{lem:bridge}. Then
$B(v)_{ij}=(i-j)v$. For fixed endpoints take $H=0$. In the
twisted case set
\[
 H(t)=(1-t/T)B(a)+(t/T)gB(a),\qquad a\in\R^d.
\]
A collision at time zero then requires
\[
 a=-\frac{(1-s)q_{-,ij}(0)+s q_{+,ij}(0)}{(i-j)s(1-s)}
\]
for some $i<j$ and $0<s<1$. Choose $a$ outside these finitely
many smooth curves. The twist then excludes collisions at $T$ as
well.

Set $q_s(t)=r_s(t)+s(1-s)t(T-t)B(v)$. An interior collision
requires $v$ to lie in the image of one of the maps
\[
 (s,t)\longmapsto -\frac{(r_s)_{ij}(t)}{(i-j)s(1-s)t(T-t)},
 \qquad 0<s<1,\quad 0<t<T .
\]
Both trajectories and $t$ itself are Lipschitz functions of
$\ell(t)=t+\int_0^t(|\dot q_-(u)|_m+|\dot q_+(u)|_m)\dd u$.
Thus the maps are locally Lipschitz in $(s,\ell)$. The image of
each compact subrectangle can be covered by $O(k^2)$ balls of
radius $O(1/k)$, whose total volume tends to zero since $d>2$.
Thus the union of the images is null. Any $v$ outside it gives the
required $H^1$-continuous path.
\end{proof}

\section{The regularized mountain pass}\label{sec:smooth}

For $\varepsilon>0$ we replace $|z|^{-\alpha}$ by
\begin{equation}\label{br:W}
 W_\varepsilon(z)=(|z|^2+\varepsilon^2)^{-\alpha/2},
                       \qquad z\in\R^d .
\end{equation}
For $F=A_0+G$ as in Lemma~\ref{lem:bridge}, this gives
\[
 F_\varepsilon(q)=K(q)+\sum_{i<j}a_{ij}\int_0^T
 W_\varepsilon\bigl(q_i(t)-q_j(t)\bigr)\dd t+G(q)
\]
on $\Hh$. For fixed $p_-,p_+\in\Omega$, write $c(F)$ for the
minimax level of $F$ over paths in $\Omega$ joining $p_-$ to $p_+$.
For the minimax level $c_\varepsilon(F)$ of $F_\varepsilon$ we
allow all paths in $\Hh$ with the same endpoints.

\begin{lemma}\label{lem:compare}%
\bookmark[level=2,dest=theorem.\thetheorem]{Lemma \thetheorem. Convergence of minimax levels}
Suppose that $p_-$ and $p_+$ can be joined in $\Omega$ and that, for
some $\varepsilon_0>0$ and every $M_0\in\R$, the set
\[
 \bigcup_{0<\varepsilon<\varepsilon_0}
       \{q\in\Hh:F_\varepsilon(q)\le M_0\}
\]
is bounded in $H^1$. Then $\lim_{\varepsilon\downarrow0}
c_\varepsilon(F)=c(F)$.
\end{lemma}

\begin{proof}
We use the following compactness observation here and in
the proof of Theorem~\ref{thm:pass}. Suppose the images $K_n$ of paths with
common endpoints lie in a closed $H^1$ ball. By weak compactness and the compact embedding
$H^1\hookrightarrow C^0$, the ball is compact in the uniform
topology. Taking closures in this topology, we obtain a compact
connected set
\[
             \mathcal K=\bigcap_{k\ge1}\overline{\bigcup_{n\ge k}K_n}
\]
containing both endpoints. Indeed, the paths share an endpoint, so
each union is connected and the closures form a decreasing sequence
of compact connected sets. Every $Z\in\mathcal K$ is the uniform
limit of a sequence $Z_j\in K_{n_j}$ with $n_j\to\infty$. The
convergence is also weak in $H^1$.

By monotonicity of the kernels, $c_\varepsilon(F)$ increases to a
limit at most $c(F)$ as $\varepsilon\downarrow0$. If the limit
were smaller, we could choose
\[
      \lim_{\varepsilon\downarrow0}c_\varepsilon(F)<B_0<B_1<B_2<c(F).
\]
Take $\varepsilon_n\downarrow0$ with $\varepsilon_n<\varepsilon_0$
and paths from $p_-$ to $p_+$ whose images $K_n$ lie in
$\{F_{\varepsilon_n}\le B_0\}$. The hypothesis puts all $K_n$ in
a common $H^1$ ball. For $Z\in\mathcal K$ choose $Z_j$ as above.
Weak lower semicontinuity of $K$, Fatou's lemma and continuity
of $G$ give
\[
             F(Z)\le\liminf_j F_{\varepsilon_{n_j}}(Z_j)\le B_0 ,
\]
since $W_{\varepsilon_{n_j}}(z_j)\to |z|^{-\alpha}$ whenever
$z_j\to z$, including the value $+\infty$ at zero.

For each $Z\in\mathcal K$, Lemma~\ref{lem:bridge} gives a uniform
neighborhood $\mathcal V_Z$ in which all collision-free trajectories
with $F\le B_1$ belong to a single path component $U_Z$ of
$\Omega\cap\{F<B_2\}$. Such trajectories exist by part~(1).
If $Y\in\mathcal K\cap\mathcal V_Z$, then $F(Y)\le B_0<B_1$.
The same approximation at $Y$ gives a collision-free trajectory
in $\mathcal V_Y\cap\mathcal V_Z$ with $F<B_1$. Hence $U_Y=U_Z$.
The map $Z\mapsto U_Z$ is locally constant on the connected set
$\mathcal K$, so $p_-$ and $p_+$ belong to the same component,
contrary to $B_2<c(F)$.
\end{proof}

Hofer~\cite{Hofer} studied the local geometry of mountain-pass
points. We need a point where the two sides of each negative
direction lie in distinct components of the entire strict sublevel.

\begin{lemma}\label{lem:selection}%
\bookmark[level=2,dest=theorem.\thetheorem]{Lemma \thetheorem. Separation in the strict sublevel}
Let $f\in C^2(\Hh,\R)$ on an affine Hilbert space $\Hh$. Suppose that
$p_-,p_+\in\Hh$ satisfy
\[
 h=\inf_{\substack{\gamma\in C([0,1],\Hh)\\
                \gamma(0)=p_-,\ \gamma(1)=p_+}}
                 \max_{s\in[0,1]} f(\gamma(s))
                  >\max\{f(p_-),f(p_+)\},
\]
and that $f$ satisfies the Palais--Smale condition at level $h$.
Let $O=\{f<h\}$, $E_h=\{f\le h\}$, and let $U$ be the path component
of $O$ containing $p_-$. Then
\begin{equation}\label{br:select}
             \overline U\cap\overline{E_h\setminus\overline U}
             \ne\varnothing .
\end{equation}
Every $u$ in this intersection is a critical point at level $h$.
For any $C^2$ curve $p\colon(-s_0,s_0)\to\Hh$ with $p(0)=u$ and
$(f\circ p)''(0)<0$, the points $p(-s)$ and $p(s)$ lie in distinct
path components of $O$ for all sufficiently small $s>0$. In particular,
$\ind^-(u,f)\le1$.
\end{lemma}

\begin{proof}
Set $A=\overline U$, $B=\overline{E_h\setminus A}$ and
\[
                 S=\{q:\dist(q,A)=\dist(q,B)\}.
\]
Any path joining the endpoints in $O$ would have maximum strictly
less than $h$. Thus $p_+\in O\setminus U$. Since the path components
of $O$ are open, $\dist(\cdot,A)-\dist(\cdot,B)$ is negative on $U$
and positive on $O\setminus U$. Hence $f\ge h$ on $S$, and
$S\cap E_h=A\cap B$ because $E_h=A\cup B$.

To find a point of $S$ at level $h$, let $\Phi_t$ be the flow of
\[
                 -\frac{\nabla f}{1+\|\nabla f\|^2}.
\]
The field is bounded and $C^1$, so the flow exists for all $t\ge0$.
Along each orbit $x$ we have
\[
   -\frac{d}{dt}f(x(t))
     =\frac{\|\nabla f(x(t))\|^2}{1+\|\nabla f(x(t))\|^2}
     \ge\|\dot x(t)\|^2.
\]
Take paths $\gamma_n$ joining the endpoints with
$\max_s f(\gamma_n(s))\le h+1/n$. Under the flow each endpoint
stays in its component of $O$. The path $\Phi_1\circ\gamma_n$
therefore meets $S$, say at $s_n$. The orbit
$x_n(t)=\Phi_t(\gamma_n(s_n))$ satisfies
\[
 h\le f(x_n(1))\le f(x_n(0))\le h+1/n,\qquad
 \int_0^1\|\dot x_n(t)\|^2\dd t\le 1/n .
\]
At some $t_n\in[0,1]$ the rate of decrease is at most $1/n$,
so $\nabla f(x_n(t_n))\to0$. By Cauchy--Schwarz,
$\|x_n(t_n)-x_n(1)\|\le n^{-1/2}$. The Palais--Smale condition
gives a convergent subsequence of $x_n(t_n)$. Its limit lies in
the closed set $S$ at level $h$, which proves \eqref{br:select}.

Fix $u\in A\cap B$. We have $f(u)=h$, and every neighborhood
of $u$ meets both $U$ and $E_h\setminus A$. The remaining
argument also applies to $f$ defined on an open subset of $\Hh$.

Suppose $Df(u)v<0$ for some $v$. For fixed small $l>0$ and all
$z$ sufficiently close to $u$, $f(z+tv)$ decreases strictly on
$[0,l]$ and the points $z+lv$ lie in a common ball in $O$.
Thus all nearby points of $O$ belong to one component, necessarily
$U$. For $z\in E_h$ near $u$ we have $z+tv\in U$ for $0<t\le l$,
so $z\in A$. This contradicts $u\in B$, proving $Df(u)=0$.

For a curve $p$ as in the statement, set $g_z(t)=f(z+p(t)-u)$.
Since $g_u'(0)=0$ and $g_u''(0)<0$, we can fix $l>0$ so small
that $p(t)\in O$ for $0<|t|\le l$ and $g_u''<0$ on $[-l,l]$.
For $z$ near $u$, $g_z$ remains strictly concave on $[-l,l]$ and
each translated endpoint lies in a ball about $p(\pm l)$ contained
in $O$.

For each such $z\in E_h$, choose $\sigma=\sigma(z)\in\{-1,1\}$
with $\sigma g_z'(0)\le0$. Strict concavity gives
$g_z(\sigma s)<g_z(0)\le h$ for $0<s\le l$, so $z+p(\sigma s)-u$
lies in the component of $O$ containing $p(\sigma l)$. If $p(-l)$ and $p(l)$ lay
in the same component, it would contain every nearby point of $O$
and hence coincide with $U$ since $u\in\overline U$. Letting $s\downarrow0$ would then
put every nearby point of $E_h$ in $A$, contrary to $u\in B$.
Thus $p(-l)$ and $p(l)$ lie in distinct components, as do $p(-s)$
and $p(s)$ for $0<s\le l$.

If $D^2f(u)$ were negative definite on a plane, Taylor's formula
would put every sufficiently small circle about $u$ in that plane
inside $O$. A semicircle would join the two sides of a negative
direction, contradicting separation.
\end{proof}

\section{A uniform lower bound on the mutual distances}\label{sec:scaling}

We allow the penalty to vary as the smoothing parameter tends to
zero. Fix a reference trajectory $X\in\Hh$ and write
\[
 D(q)=\|q-X\|_{L^2_m}^2
     =\int_0^T |q(t)-X(t)|_m^2\dd t .
\]
Let $\varepsilon_n\ge0$ tend to zero. For
$W_\varepsilon(z)=(|z|^2+\varepsilon^2)^{-\alpha/2}$, put
\begin{equation}\label{sc:functionals}
 \begin{aligned}
 U_n(q)&=\sum_{i<j}a_{ij}W_{\varepsilon_n}(q_i-q_j),\qquad q\in E,\\
 F_n(q)&=K(q)+\int_0^T \bigl(U_n(q(t))+V(t,q(t))\bigr)\dd t
                 +P_n(D(q)),\qquad q\in\Hh .
 \end{aligned}
\end{equation}
We take $P_n\in C^2([0,\infty),[0,\infty))$ and assume the uniform
bound
\begin{equation}\label{sc:penalty}
 |P_n'(s)|+s|P_n''(s)|\le C
       \qquad(s\ge0,\ n\ge1).
\end{equation}
Set $\mathcal D_n=\Hh$ for $\varepsilon_n>0$ and
$\mathcal D_n=\Omega$ for $\varepsilon_n=0$.

\begin{proposition}\label{prop:separation}%
\bookmark[level=2,dest=theorem.\thetheorem]{Proposition \thetheorem. Uniform separation}
Assume \eqref{range} and \eqref{sc:penalty}. Let $u_n\in\mathcal D_n$
be critical points of $F_n$ with $\|u_n\|_{H^1}$ and $F_n(u_n)$
uniformly bounded. Assume that for each $n$ either
$\ind^-(u_n,F_n)=0$ or $u_n$ has the following separation property.
For every $C^2$ curve $p\colon(-s_0,s_0)\to\mathcal D_n$ with
$p(0)=u_n$ and
$(F_n\circ p)''(0)<0$, the points $p(-s)$ and $p(s)$ lie in distinct
path components of
\[
           \mathcal O_n=\{q\in\mathcal D_n:F_n(q)<F_n(u_n)\}
\]
for all sufficiently small $s>0$.

Then there is a $d_*>0$ such that
\[
 \min_{t\in[0,T]}\min_{i<j}|u_{n,i}(t)-u_{n,j}(t)|\ge d_*
\]
for all sufficiently large $n$.
\end{proposition}

The proof uses the convergence of the rescaled action twice.
At zero variation it gives an index bound that leaves only a
binary cluster. Along a loop of variations it lets us rule out
this last case by separation.

For the rescaling, assume only that $u_n\in\mathcal D_n$ are
critical points of $F_n$ with bounded $H^1$ norms and bounded
critical values, and that their least mutual distances $d_n$
tend to zero. After passing to a subsequence and relabeling
the bodies, we may assume that $d_n=|u_{n,1}(t_n)-u_{n,2}(t_n)|$.
For fixed collision-free endpoints the uniform $1/2$-H\"older
bound keeps $t_n$ a positive distance from $0$ and $T$.

In the mass metric on $E$ the Euler--Lagrange equation reads
\[
 \ddot u_n=\nabla_m U_n(u_n)+f_n,\qquad
 f_n=\nabla_m V(t,u_n)+2P_n'(D(u_n))(u_n-X).
\]
The pair forces sum to zero, so $\nabla_m U_n$ lies in the
center-of-mass space. The right-hand side is continuous, hence
$u_n\in C^2$. The $H^1$ bound and \eqref{sc:penalty} give
$\|f_n\|_\infty\le C$.

In the twisted case, integration by parts gives
$\dot u_n(T)=g\dot u_n(0)$. Extend $u_n$ and $X$ by the twist.
By equivariance, $u_n$ satisfies the equation across each junction.
Since the integrands are $T$-periodic, we can work on
$[t_n-T/2,t_n+T/2]$ and extend variations back to $[0,T]$ by
the twist.

The energy $e_n=\tfrac12|\dot u_n|_m^2-U_n(u_n)$ satisfies
$e_n'=\langle\dot u_n,f_n\rangle_m$. The bound on $f_n$ and the
inequality $\|e_n\|_1\le F_n(u_n)$ give
\[
 \|e_n\|_\infty\le T^{-1}\|e_n\|_1+\|e_n'\|_1\le C.
\]
We rescale at closest approach by setting
\begin{equation}\label{sc:scales}
 \delta_n=\max\{d_n,\varepsilon_n\},\quad
 \tau_n=\delta_n^{1+\alpha/2},\quad
 \lambda_n=\varepsilon_n/\delta_n,\quad
 y_i^n(s)=\frac{u_{n,i}(t_n+\tau_n s)-u_{n,1}(t_n)}{\delta_n}.
\end{equation}
Since $u_n\in\mathcal D_n$, we have $\delta_n>0$ even if $d_n=0$.
The rescaled time intervals exhaust $\R$. Pass to a subsequence
with $\lambda_n\to\lambda\in[0,1]$. Write $t=t_n+\tau_n s$ and
$y_{ij}^n=y_i^n-y_j^n$. Since
$\delta_n^\alpha W_{\varepsilon_n}(\delta_n z)=W_{\lambda_n}(z)$,
the equation of motion and the energy identity become
\begin{equation}\label{sc:scaled}
 \begin{aligned}
 m_i(y_i^n)''&=\sum_{j\ne i}a_{ij}\nabla W_{\lambda_n}(y_{ij}^n)
                    +\delta_n^{1+\alpha}m_i f_{n,i}(t),\\
 \tfrac12\sum_i m_i |(y_i^n)'|^2
   &=\delta_n^\alpha e_n(t)+\sum_{i<j}a_{ij}W_{\lambda_n}(y_{ij}^n).
 \end{aligned}
\end{equation}
Our choice of scale gives $|y_{ij}^n|^2+\lambda_n^2\ge1$ for every
$i\ne j$. This bounds the pair potentials and forces uniformly,
so \eqref{sc:scaled} bounds all velocities and accelerations.

For a set of bodies $I$ and a compact interval $J$, write
\[
 \mathcal B_J(z)=\int_J\left(\tfrac12\sum_{i\in I}m_i|z_i'|^2+
             \sum_{\substack{i<j\\i,j\in I}}a_{ij}W_\lambda(z_i-z_j)
                      \right)\dd s .
\]
We call $v\in H^1_0(J,(\R^d)^I)$ centered if $\sum_{i\in I}m_iv_i=0$.
For such $v$ set
$(T_nv)_i(t_n+\tau_n s)=\delta_n v_i(s)$ for $i\in I$ and $s\in J$.
For large $n$, $t_n+\tau_n J$ lies in the interior of the chosen
time interval.
Set $T_nv=0$ elsewhere on that interval and on all other bodies.
In the twisted case extend $T_nv$ by $g$ from $[t_n-T/2,t_n+T/2]$ and
restrict to $[0,T]$.
Put $\rho_n=\delta_n^2/\tau_n=\tau_n\delta_n^{-\alpha}$.

\begin{lemma}\label{lem:rescale}%
\bookmark[level=2,dest=theorem.\thetheorem]{Lemma \thetheorem. The limiting cluster and convergence of action differences}
After passage to a subsequence, there is a set $I$ containing
$1$ and $2$ such that $y_i^n\to y_i$ in $C^2_{\rm loc}(\R)$
for $i\in I$. The limits satisfy $|y_i-y_j|^2+\lambda^2\ge1$
for distinct $i,j\in I$ and
\begin{equation}\label{sc:cluster}
 m_i y_i''=\sum_{j\in I\setminus\{i\}}a_{ij}
               \nabla W_\lambda(y_i-y_j),\qquad i\in I .
\end{equation}
On each fixed finite-dimensional space of centered variations supported in $J$,
\begin{equation}\label{sc:transfer}
 \frac{F_n(u_n+T_nv)-F_n(u_n)}{\rho_n}
      \xrightarrow{\ C^2\ }\mathcal B_J(y+v)-\mathcal B_J(y)
\end{equation}
on compact subsets. For $\lambda=0$ we restrict to the open set
where $y+v$ has no internal collision on $J$. On each such compact
set, $u_n+T_nv\in\mathcal D_n$ for all sufficiently large $n$.
\end{lemma}

\begin{proof}
Pass to a subsequence on which each $|y_i^n(0)|$ stays bounded or
tends to infinity. The set $I$ of indices in the first group contains
$1$ and $2$, since $y_1^n(0)=0$ and $|y_2^n(0)|\le1$. On any compact
time interval the velocity bound keeps the bodies in $I$ in a
bounded region, while their distances from all other bodies tend
uniformly to infinity. By Arzel\`a--Ascoli and a diagonal argument,
$y_i^n\to y_i$ in $C^1_{\rm loc}$ for $i\in I$ along a further
subsequence. The inequality $|y_i-y_j|^2+\lambda^2\ge1$ for
internal pairs gives locally uniform convergence of the internal
forces. All other terms on the right of the rescaled equations for
$i\in I$ tend locally uniformly to zero. Hence the convergence is
$C^2_{\rm loc}$ and the limit solves \eqref{sc:cluster}.

Changing variables in the kinetic and internal potential terms
gives the right side of \eqref{sc:transfer} with $y^n,\lambda_n$ in place of
$y,\lambda$. Since $y_i^n\to y_i$ in $C^1(J)$ for $i\in I$, the
kinetic terms converge as quadratic polynomials in $v$. The internal kernels and their first two
derivatives converge uniformly on the compact ranges in question. When $\lambda=0$ the internal
distances there have a common positive lower bound. For a pair
with only one body in $I$, the rescaled distance tends uniformly
to infinity even after the bounded displacement. Its potential and
first two derivatives thus tend uniformly to zero. All other pairs
are unchanged. These bounds also ensure admissibility when
$\varepsilon_n=0$.

Write $H_n(q)=\int_0^T V(t,q(t))\dd t+P_n(D(q))$. On the segments
joining $u_n$ to $u_n+T_nv$ we have the uniform estimates
\[
 |DH_n(q)[h]|\le C\|h\|_{L^1_m},\qquad
 |D^2H_n(q)[h,h]|\le C\|h\|_{L^2_m}^2 .
\]
Indeed, $q$ stays uniformly bounded on these segments. For the
penalty Hessian, Cauchy--Schwarz gives the bound
$(2|P_n'|+4D(q)|P_n''|)\|h\|_{L^2_m}^2$ with both derivatives
evaluated at $D(q)$. The displacement $T_nv$ has size $O(\delta_n)$
on an interval of length $\tau_n|J|$. Thus, after division by
$\rho_n$, the change in $H_n$ and its first derivatives with
respect to the coefficients of $v$ are $O(\delta_n^{1+\alpha})$.
The second derivatives are $O(\delta_n^{2+\alpha})$ by polarization.
This proves \eqref{sc:transfer}.
\end{proof}

In the next two lemmas let $y$ be any entire solution of
\eqref{sc:cluster} with $|I|\ge2$ and $|y_i-y_j|^2+\lambda^2\ge1$
for distinct $i,j\in I$. Here $0\le\lambda\le1$ and \eqref{range} holds.
With $H_{ij}=D^2W_\lambda(y_i-y_j)$, the second variation on
compactly supported $H^1$ variations of the cluster is
\begin{equation}\label{sc:form}
 Q(v)=\int_\R\left(\sum_{i\in I}m_i|v_i'|^2+
      \sum_{\substack{i<j\\i,j\in I}}a_{ij}
      (v_i-v_j)^\top H_{ij}(v_i-v_j)\right)\dd s .
\end{equation}
Let $\chi_R$ equal one on $[-R,R]$, vanish outside $[-2R,2R]$
and be linear in between.

\begin{lemma}\label{lem:trace}%
\bookmark[level=2,dest=theorem.\thetheorem]{Lemma \thetheorem. The index of a cluster of three or more bodies}
If $|I|\ge3$, then $\ind^-(Q)\ge2$.
\end{lemma}

\begin{proof}
Suppose that $|I|\ge3$ and
\begin{equation}\label{sc:index}
                         \ind^-(Q)\le1 .
\end{equation}
We shall choose displacements of two bodies and test the mixed
second variation on a third.

Write $Q(v,w)$ for the associated bilinear form. Choose $w$ with
$Q(w)<0$ if such a variation exists, and take $w=0$ otherwise.
By \eqref{sc:index}, $Q$ is nonnegative on $\ker Q(w,\cdot)$.
For constant displacements $c=(c_p)_{p\in I}$ write
\[
             Q(w,\chi_R c)=\sum_{p\in I}h_p\cdot c_p .
\]
Once $(-R,R)$ contains $\supp w$, the vectors $h_p$ are independent
of $R$. Their sum is zero because a common translation gives
$Q(w,\chi_R c)=0$. If $h_j\ne0$ for some $j$, choose $i$ with
$h_i\cdot h_j<0$ and orthonormal coordinates in which
\[
       h_j=|h_j|e_1,\qquad h_i=|h_j|(-a e_1+b e_2),
       \qquad a>0,\quad b\ge0 .
\]
If all $h_p$ vanish, take any $i\ne j$ and set $a=b=0$.

Let $J_0$ be the quarter-turn $e_1\mapsto e_2$, $e_2\mapsto-e_1$,
extended by zero on the orthogonal complement, and let $P$ be
the orthogonal projection onto that complement. Set
$L=a\,\mathrm{Id}+bJ_0$. For each $k=1,\ldots,d$ take the two
displacements
\[
              (c_i,c_j)=(e_k,Le_k),\qquad (0,bPe_k),
\]
with all other components zero. Since $L^\top h_j=-h_i$ and
$Ph_j=0$, each test $\chi_R c$ lies in $\ker Q(w,\cdot)$.

For each pair $p,q$, summing $(c_p-c_q)(c_p-c_q)^\top$ over
these tests gives a nonnegative multiple of the identity. In fact,
$J_0^\top=-J_0$ and $J_0J_0^\top=\mathrm{Id}-P$ give, for all
scalars $s,t$,
\[
 (s\,\mathrm{Id}+tL)(s\,\mathrm{Id}+tL)^\top+t^2b^2P
       =\bigl((s+ta)^2+t^2b^2\bigr)\mathrm{Id}.
\]
For the pair $p,q$ take $s=\mathbf 1_{p=i}-\mathbf 1_{q=i}$ and
$t=\mathbf 1_{p=j}-\mathbf 1_{q=j}$. The contribution of each pair
to the sum of the second variations is therefore nonpositive, since
\[
 \Delta W_\lambda(z)=
 \alpha\,\frac{(\alpha+2-d)|z|^2-d\lambda^2}
                  {(|z|^2+\lambda^2)^{2+\alpha/2}}\le0 .
\]
The kinetic terms sum to $O(1/R)$ because
$\int_\R|\chi_R'|^2\dd s=2/R$. Each test $v_R=\chi_R c$ thus
satisfies $0\le Q(v_R)\le C/R$.

Given a fixed compactly supported test $\psi$, put
$\psi_0=\psi-Q(w,\psi)w/Q(w)$ if $w\ne0$ and $\psi_0=\psi$
otherwise. Cauchy--Schwarz on $\ker Q(w,\cdot)$ gives
\[
       |Q(v_R,\psi)|^2=|Q(v_R,\psi_0)|^2
                \le Q(v_R)Q(\psi_0)\longrightarrow0.
\]
Take $\psi$ supported on a third body $r$. For the first family
of displacements and all sufficiently large $R$, the mixed term
$Q(v_R,\psi)$ equals
\[
 -\int_\R \psi_r\cdot
      (a_{ri}H_{ri}+a_{rj}H_{rj}L)e_k\dd s .
\]
This integral is independent of $R$ and hence vanishes. Varying
$\psi_r$ and $k$ and using continuity, we obtain
$a_{ri}H_{ri}+a_{rj}H_{rj}L=0$ pointwise.

At $s=0$ choose a unit vector $x$ perpendicular to both $y_r-y_i$
and $y_r-y_j$. Such a vector exists since $d\ge3$. For $p=i,j$,
\[
 H_{rp}x=-\kappa_{rp}x,\qquad
 \kappa_{rp}=\alpha(|y_r-y_p|^2+\lambda^2)^{-1-\alpha/2}>0 .
\]
By symmetry of $H_{rj}$ and the identity $x^\top Lx=a$,
\[
 0=x^\top(a_{ri}H_{ri}+a_{rj}H_{rj}L)x
   =-a_{ri}\kappa_{ri}-a\,a_{rj}\kappa_{rj}<0 .\qedhere
\]
\end{proof}

In the binary case the index bound forces the angular momentum
to be nonzero. Rotating part of the orbit out of its plane
will give a loop below the critical level except at its base point.

\begin{lemma}\label{lem:binary}%
\bookmark[level=2,dest=theorem.\thetheorem]{Lemma \thetheorem. A loop of binary variations}
Suppose $I=\{1,2\}$ and $\ind^-(Q)\le1$. For some compact interval
$J$ there is a smooth loop $v_\beta$, $-\pi\le\beta\le\pi$, in a
two-dimensional space of centered variations in $H^1_0(J,(\R^d)^I)$
such that $v_0=0$, $v_{-\pi}=v_\pi$ and, for some $c>0$,
\[
 G(\beta):=\mathcal B_J(y+v_\beta)-\mathcal B_J(y)\le-c\beta^2 .
\]
The two bodies of $y+v_\beta$ stay a positive distance apart on
$J$, uniformly in $\beta$.
\end{lemma}

\begin{proof}
Let $\mu=m_1m_2/(m_1+m_2)$ be the reduced mass. The relative
position $\xi=y_2-y_1$ satisfies
\begin{equation}\label{sc:binary}
 \xi''=-a(s)\xi,\qquad
 a(s)=\frac{\alpha a_{12}}{\mu}
                (|\xi(s)|^2+\lambda^2)^{-1-\alpha/2}>0 .
\end{equation}
A relative displacement $w$ corresponds to the centered variation
\[
             v(w)=\frac{1}{m_1+m_2}(-m_2 w,m_1 w).
\]
This leaves the motion of the center of mass unchanged. Thus
$\mathcal B_J(y+v(w))-\mathcal B_J(y)=B(\xi+w)-B(\xi)$, where
\[
       B(z)=\int_J\left(\tfrac{\mu}{2}|z'|^2+
                                      a_{12}W_\lambda(z)\right)\dd s .
\]

The angular momentum $\xi\wedge\xi'$ is constant. If it vanishes,
uniqueness for the linear equation with coefficient $a(s)$ confines
$\xi$ to a fixed line, which we may choose arbitrarily if
$\xi\equiv0$. For every vector $e$ perpendicular to the line and
every $R\ge1$,
\[
 Q(v(\chi_R e))=\mu |e|^2\int_\R (|\chi_R'|^2-a\chi_R^2)\dd s
 \le\mu |e|^2\left(2/R-\int_{-1}^1 a(s)\dd s\right).
\]
For large $R$ two independent transverse vectors give a negative
plane, contrary to the index bound.

With nonzero angular momentum the orbit lies in the plane spanned
by $\xi(0),\xi'(0)$ and avoids the origin. We shall rotate a
segment of this orbit while fixing both endpoints. In the orbital
plane choose a unit vector $M$ perpendicular to $\xi'(0)$ so that
$h=\xi\cdot M$ is positive at zero. On the component $(A,B_*)$
of $\{h>0\}$ containing zero, we have $h''=-ah<0$ and $h'(0)=0$.
The tangents at any two interior points on opposite sides of zero
bound the graph from above. Thus both endpoints are finite and
$h'(A)>0$.

Fix a compact interval $J$ containing $[A,B_*]$ in its interior.
Choose a unit normal $e$ to the orbital plane and put
\[
 f=h\mathbf 1_{(A,B_*)},\qquad
 d_\beta=(\cos\beta-1)M+\sin\beta\,e,\qquad
 z_\beta=\xi+f d_\beta,\qquad -\pi\le\beta\le\pi .
\]
Since $h$ vanishes at both endpoints, $f\in H^1_0(J)$. On
$(A,B_*)$ the map $\xi\mapsto z_\beta$ rotates the orbit in the
$M,e$ plane and fixes its orthogonal complement. Outside this
interval the orbit is unchanged. Thus $|z_\beta|=|\xi|$ and
$|z_\beta'|=|\xi'|$ almost everywhere, so $B(z_\beta)=B(\xi)$.

To lower the action we use the corner at $A$. The velocity jump
there is $z_\beta'(A+)-z_\beta'(A-)=h'(A)d_\beta$. Take
$\chi\in C_c^\infty(\operatorname{int}J)$ with $\chi(A)=1$ and
$\chi(B_*)=0$. The curve $z_\beta$ solves the binary equation on
each of the three pieces. On integrating by parts, only the jump
at $A$ contributes, giving
\[
           DB(z_\beta)[\chi d_\beta]=-\mu h'(A)|d_\beta|^2 .
\]
For small $\eta>0$ the segments from $z_\beta$ to
$z_\beta+\eta\chi d_\beta$ stay at distance at least
$\tfrac12\min_J|\xi|$ from zero, uniformly in $\beta$. Along these
segments the Hessian of $B$ is uniformly bounded on $H^1_0(J)$.
Set $w_\beta=(f+\eta\chi)d_\beta$ and $v_\beta=v(w_\beta)$.
Taylor's formula and
$\|\chi d_\beta\|_{H^1}=|d_\beta|\|\chi\|_{H^1}$ give
\[
 G(\beta)=B(\xi+w_\beta)-B(\xi)
       =-\eta\mu h'(A)|d_\beta|^2+O(\eta^2|d_\beta|^2).
\]
Fix $\eta$ sufficiently small. Since
$|d_\beta|=2|\sin(\beta/2)|\ge 2|\beta|/\pi$, we have
$G(\beta)\le-c\beta^2$ for some $c>0$.
Since $d_\beta$ runs around a circle through zero in the
$M,e$ plane, $v_\beta$ traces a smooth loop through zero in the
plane spanned by $v((f+\eta\chi)M)$ and $v((f+\eta\chi)e)$.
\end{proof}

\Needspace{5\baselineskip}
\pdfbookmark[2]{Proof of Proposition 4.1}{proof.prop:separation}
\begin{proof}[Proof of Proposition~\ref{prop:separation}]
If the conclusion fails, the least mutual distances tend to zero
along a subsequence. Apply Lemma~\ref{lem:rescale} to this subsequence.
Both alternatives in the proposition give $\ind^-(u_n,F_n)\le1$.
In the separation case this follows from the semicircle argument
of Lemma~\ref{lem:selection}. Suppose $Q$ were negative definite
on a plane. Subtracting the mean
$\bar v=\sum_{i\in I}m_iv_i/\sum_{i\in I}m_i$ from each component
preserves the pair differences and reduces $Q$ by
$(\sum_{i\in I}m_i)\int_\R|\bar v'|^2\dd s$. The resulting map is
injective on the plane, since $Q$ is nonnegative on common
translations. Take $J$ large enough to contain the supports of a
basis in its interior. By \eqref{sc:transfer} at $v=0$, the image
of the centered plane under $T_n$ would be a negative plane for
$F_n$ for all large $n$. We conclude that $\ind^-(Q)\le1$.

Lemma~\ref{lem:trace} now gives $I=\{1,2\}$. Take the loop
$v_\beta$ of Lemma~\ref{lem:binary} and put
$p_n(\beta)=u_n+T_nv_\beta$. The variations $v_\beta$ form a compact
set in a fixed plane. They are admissible even for $\lambda=0$
since each $y+v_\beta$ is collision-free on $J$.
Lemma~\ref{lem:rescale} thus gives $p_n(\beta)\in\mathcal D_n$
for every $\beta$ and all large $n$. By \eqref{sc:transfer} and the chain rule,
\[
 G_n(\beta):=\rho_n^{-1}\bigl(F_n(p_n(\beta))-F_n(u_n)\bigr)
              \longrightarrow G(\beta)\quad\text{in }C^2([-\pi,\pi]).
\]
Both functions vanish at zero, and $G_n'(0)=G'(0)=0$ by
criticality. Integrating twice, we obtain
\[
 |G_n(\beta)-G(\beta)|
    \le\tfrac12\|G_n''-G''\|_\infty\,\beta^2 .
\]
For all large $n$ this gives $G_n(\beta)\le-c\beta^2/2$ and
$G_n''(0)\le-c$. Thus $(F_n\circ p_n)''(0)=\rho_n G_n''(0)<0$.
The index is positive, so the separation hypothesis applies to
$p_n$. For every $0<s<\pi$ the arc through $p_n(\pi)=p_n(-\pi)$
joins $p_n(s)$ to $p_n(-s)$ in $\mathcal O_n$, contradicting
separation.
\end{proof}

\section{From local sublevels to a collision-free mountain pass}\label{sec:local}

Until the proof of Theorem~\ref{thm:pass}, we fix a
collision trajectory $X\in\Hh$ of finite action $c=A(X)$. Write
$D(q)=\|q-X\|_{L^2_m}^2$ and let $A_\varepsilon$ denote the action
with pair kernels \eqref{br:W}.

\Needspace{5\baselineskip}
\pdfbookmark[2]{Proof of Theorem 1.1(1)}{proof.thm:local(1)}
\begin{proof}[Proof of Theorem~\ref{thm:local}(1)]
Fix $L>0$. For each $\varepsilon>0$ let $u_\varepsilon$ minimize
$A_\varepsilon+LD$ on $\Hh$. The direct method applies because
$K+LD$ controls the $H^1$ norm and the potential terms are
continuous under uniform convergence. Comparison with $X$ gives
\[
 A_\varepsilon(u_\varepsilon)+LD(u_\varepsilon)\le c.
\]
Along a sequence $\varepsilon\downarrow0$ the minimizers converge
weakly in $H^1$ and uniformly to some $u_L$. They have index zero,
so Proposition~\ref{prop:separation} with $P_n(s)=Ls$ keeps all
mutual distances uniformly positive. Hence $u_L\in\Omega$, and
weak lower semicontinuity of $K$ and Fatou's lemma give
\[
                 A(u_L)+LD(u_L)\le c.
\]
Since $X$ has a collision, $D(u_L)>0$. Thus $A(u_L)<c$ for
every $L$, and $D(u_L)\le c/L$. As $L\to\infty$,
Lemma~\ref{lem:compact} gives $u_L\to X$ strongly in $H^1$.
\end{proof}

For the local mountain pass we need a prescribed $h\ge c$ to be
a regular value of $A+\Lambda D$ on $\Omega$. Since $D>0$ there,
we can solve the level equation for $\Lambda$. Put
\[
                  R_h(q)=\frac{h-A(q)}{D(q)} .
\]
Wherever $A+\Lambda D=h$, we have $R_h=\Lambda$ and
$R_h'=-(A'+\Lambda D')/D$. Thus it suffices to choose a regular
value $\Lambda$ of $R_h$.

\begin{lemma}\label{lem:sard}%
\bookmark[level=2,dest=theorem.\thetheorem]{Lemma \thetheorem. Critical values of the penalty quotient}
For each $h\ge c$, the set of critical values of $R_h\colon\Omega\to\R$ has Lebesgue
measure zero.
\end{lemma}

\begin{proof}
Write $U_0(q)=\sum_{i<j}a_{ij}|q_i-q_j|^{-\alpha}$ for the pair potential
on configurations. A critical point $q$ of $R_h$ with value
$\lambda$ satisfies
\[
 \ddot q=\nabla_m U_0(q)+\nabla_m V(t,q)+2\lambda(q-X(t)).
\]
The right-hand side is continuous, so $q\in C^2([0,T],E)$.
Let $S(z)$ solve this equation with initial data and parameter
$z=(q(0),\dot q(0),\lambda)\in E\times E\times\R$. The data giving
collision-free solutions on $[0,T]$ form an open set on which $S$
is smooth as a map into $C^2([0,T],E)$. Indeed, since $X$ is
continuous, the equation and initial conditions define a smooth
system with values in $C^0([0,T],E)\times E\times E$. Its
linearization in $q$ is invertible by existence and uniqueness
for linear initial value problems. Both assertions follow from the
implicit function theorem.

Let $\Pi$ be the $H^1$ orthogonal projection onto the closed affine
space $\Hh$ of trajectories satisfying the endpoint conditions.
The function $R_h\circ\Pi\circ S$ is smooth wherever $\Pi S(z)\in\Omega$.
At each critical point $q$ of $R_h$ we have $S(z)=\Pi S(z)=q$ for
the corresponding data $z$. The chain rule makes $z$ a critical
point of the composite with the same value. Sard's theorem~\cite{Sard}
applied to this finite-dimensional function proves the claim.
\end{proof}

Under uniform convergence the action may drop. We therefore seek
a local connection near $X$ at every level $h\ge A(X)$.

\begin{proposition}\label{prop:uniform}%
\bookmark[level=2,dest=theorem.\thetheorem]{Proposition \thetheorem. Local connections in the uniform topology}
Fix $h\ge A(X)$ and an open neighborhood $W$ of $X$ in the
uniform topology of $\Hh$. There exist an open uniform neighborhood
$B$ of $X$ contained in $W$ and a number $\eta>0$ such that, for
every $b$ with $|b-h|<\eta$, any two points of $B\cap O_b$ can be
joined by an $H^1$-continuous path in $W\cap O_b$.
\end{proposition}

\begin{proof}
If the assertion fails, there are $b_n\to h$ and pairs
$p_n^\pm\in W\cap O_{b_n}$ tending uniformly to $X$ that cannot be
joined in $W\cap O_{b_n}$. To confine the penalized sublevel to
$W$, choose a regular value $\Lambda>0$ of $R_h$ so large that
\begin{equation}\label{loc:gate}
       A(q)\le h+1,\quad D(q)\le 2(h+1)/\Lambda
                             \quad\Longrightarrow\quad q\in W .
\end{equation}
Indeed, a bound on $K(q_j)$ together with $D(q_j)\to0$ implies
uniform convergence to $X$ by compactness, and
Lemma~\ref{lem:sard} gives arbitrarily large regular values.

To preserve the endpoint actions, take $r_n\downarrow0$ with
$D(p_n^\pm)\le r_n$ and set
\[
 P_n(s)=\Lambda s\chi(s/r_n),\qquad B_n=A+P_n\circ D,
\]
where $\chi\colon[0,\infty)\to[0,1]$ is smooth, vanishes on
$[0,1]$ and equals one on $[2,\infty)$. Then
$0\le\Lambda s-P_n(s)\le2\Lambda r_n$. Differentiation gives
\eqref{sc:penalty} uniformly in $n$, since the derivatives of
$\chi$ vanish outside $[1,2]$.

Write $h_n$ for the minimax level of $B_n$ over paths in $\Omega$
from $p_n^-$ to $p_n^+$. For all sufficiently large $n$,
\begin{equation}\label{loc:value}
 a_n:=\max_\pm A(p_n^\pm)<b_n\le h_n,\qquad h_n\longrightarrow h .
\end{equation}
On $\{B_n<b_n\}$ we have $A<b_n$ and $D\le b_n/\Lambda+2r_n$.
For large $n$ it follows from \eqref{loc:gate} that
$\Omega\cap\{B_n<b_n\}\subset W\cap O_{b_n}$. Since no path
there joins the endpoints, $h_n\ge b_n$.

For the upper bound fix $\zeta>0$ and apply
Lemma~\ref{lem:bridge}(2) at $X$ to the fixed functional
$F=A+\Lambda D$ with levels $h+\zeta$ and $h+2\zeta$. Since
$\limsup_n\max_\pm F(p_n^\pm)\le h$, for all large $n$ the lemma
gives a path in $\Omega$ along which $B_n\le F<h+2\zeta$.
Thus the path class is nonempty and $\limsup_n h_n\le h$.

The gap $h_n-a_n$ may shrink, so we choose the smoothing parameter
separately for each $n$. Keeping the penalty fixed, we have
\[
 B_{n,\varepsilon}:=A_\varepsilon+P_n\circ D
               \ge K+\Lambda D-2\Lambda r_n
\]
and hence a uniform $H^1$ bound on each sublevel.
Lemma~\ref{lem:compare} allows us to choose $0<\varepsilon_n<1/n$
so that the minimax value $\widetilde h_n$ on $\Hh$ satisfies
\[
       \max\{a_n,h_n-1/n\}<\widetilde h_n\le h_n .
\]
Since $B_{n,\varepsilon_n}(p_n^\pm)\le a_n$, the regularized pass
lies strictly above both endpoints.

For fixed $n$ and $\varepsilon>0$, any Palais--Smale sequence for
$B_{n,\varepsilon}$ has, by the sublevel bound, a subsequence
$q_j$ converging weakly in $H^1$ and uniformly to some $q$.
The potential and penalty terms in $B_{n,\varepsilon}'(q_j)[q_j-q]$
tend to zero by uniform convergence. Weak convergence then gives
$\|\dot q_j-\dot q\|_{L^2_m}^2\to0$, proving the Palais--Smale
condition.

Lemma~\ref{lem:selection} gives a critical point $u_n$ of
$B_{n,\varepsilon_n}$ at level $\widetilde h_n\to h$ with the
separation property. By the sublevel bound and
Proposition~\ref{prop:separation}, a subsequence converges weakly
in $H^1$ and uniformly to some $u\in\Omega$. Since $D(u)>0$,
we have $D(u_n)>2r_n$ for all large $n$. Thus $P_n(s)=\Lambda s$
near $D(u_n)$. The pair forces converge uniformly since the mutual
distances stay bounded away from zero. Testing the critical point
equations against $u_n-u$ as above gives strong $H^1$ convergence.
Passing to the limit in the values and derivatives yields
\[
                 A(u)+\Lambda D(u)=h,\qquad A'(u)+\Lambda D'(u)=0,
\]
contrary to the choice of $\Lambda$.
\end{proof}

\Needspace{5\baselineskip}
\pdfbookmark[2]{Proof of Theorem 1.1(2)}{proof.thm:local(2)}
\begin{proof}[Proof of Theorem~\ref{thm:local}(2)]
Given $W$, take an open uniform neighborhood $W_0$ of $X$ and
$\sigma>0$ with $W_0\cap\{A<c+\sigma\}\subset W$. Otherwise there
would be $Z_j\notin W$ converging uniformly to $X$ with
$A(Z_j)<c+1/j$, contrary to Lemma~\ref{lem:compact}. Apply
Proposition~\ref{prop:uniform} at $h=c$ with outer neighborhood $W_0$.
Intersect the resulting inner neighborhood with $W$ and reduce
$\eta$ to at most $\sigma$. The inner neighborhood is open in $H^1$,
and each connecting path lies in $W_0\cap O_b\subset W\cap O_b$.
\end{proof}

For each fixed $M$, a uniform neighborhood of $X$ excludes all
collision-free critical points of index zero and action at most
$M$. Indeed, any sequence of such points converging uniformly to
$X$ would be bounded in $H^1$ since $K\le M$.
Proposition~\ref{prop:separation} with $\varepsilon_n=0$ and $P_n=0$
would then force $X$ to be collision-free.

\begin{corollary}\label{cor:replace}%
\bookmark[level=2,dest=theorem.\thetheorem]{Corollary \thetheorem. Local replacement of paths}
Let $W$ be an open $H^1$ neighborhood of $X$. There exist an
open $H^1$ neighborhood $B$ of $X$ contained in $W$ and a number
$\eta>0$ with the following property. If $p,q\in B\cap\Omega$ are distinct and
$b=\max\{A(p),A(q)\}<c+\eta$, then some path $\gamma$ in
$W\cap\Omega$ from $p$ to $q$ satisfies
$A(\gamma(s))<b$ for every $0<s<1$.
\end{corollary}

\begin{proof}
Take $B,\eta$ from Theorem~\ref{thm:local}(2). Lower semicontinuity
allows us to shrink $B$ so that $A>c-\eta$ on $B$. By the preceding
observation with $M=c+\eta$, we may also exclude critical points
of index zero below $c+\eta$ in $B\cap\Omega$.

From each endpoint of action $b$ take a short descending segment
in $B\cap\Omega$, along the negative gradient at a regular point
or a negative direction at a critical point. Leave any lower endpoint
fixed. Join the resulting points of $B\cap O_b$ in $W\cap O_b$ by
Theorem~\ref{thm:local}(2) and attach each descending segment at
the corresponding end.
\end{proof}

\Needspace{5\baselineskip}
\pdfbookmark[2]{Proof of Theorem 1.2}{proof.thm:pass}
\begin{proof}[Proof of Theorem~\ref{thm:pass}]
Write $c=c_*$ and let $\gamma_n$ be the paths in the hypothesis.
Denote closure in the uniform topology by $\overline{\,\cdot\,}^{\,\infty}$.
By the compactness argument of Lemma~\ref{lem:compare},
\[
 \mathcal K=\bigcap_{k\ge1}\overline{\bigcup_{n\ge k}
                         \gamma_n([0,1])}^{\,\infty}
\]
is a compact connected set containing both endpoints. Each of its
points is a uniform limit of trajectories along a subsequence of
the paths. Lower semicontinuity gives $A\le c$ on $\mathcal K$.

Let $U$ be the path component of $O_c$ containing $q_-$. To locate
its boundary in $\mathcal K$, fix $Y\in O_c$. For $Z$ uniformly
close to $Y$, the segment $Z_s=(1-s)Z+sY$ lies in $\Omega$ and
\begin{equation}\label{gl:straight}
 A(Z_s)\le(1-s)A(Z)+sA(Y)+2L_Ys(1-s)\|Z-Y\|_\infty .
\end{equation}
Indeed, $K$ is convex and the potential integral is Lipschitz
with constant $L_Y$ in a uniform ball about $Y$. The last term
comes from comparing the integral at $Z_s$ with the weighted
average of its values at $Z$ and $Y$. For $A(Z)\le c$ and
$2L_Y\|Z-Y\|_\infty<c-A(Y)$ we get $Z_s\in O_c$ for $0<s\le1$.

In particular, $q_+\notin\overline U^{\,\infty}$. Otherwise such
a segment would join $q_+$ to $U$ in $O_c$, contrary to the
definition of $c$. Since $\mathcal K$ is connected, there is a point
\begin{equation}\label{gl:boundary}
 u\in\mathcal K\cap\overline U^{\,\infty}
   \cap\overline{\mathcal K\setminus\overline U^{\,\infty}}^{\,\infty}.
\end{equation}
If $u\in O_c$, the same segment argument would give $u\in U$.
For every nearby $Z\in\mathcal K$ we would then have
$(1-s)Z+su\in U$ for $0<s\le1$. Letting $s\downarrow0$ gives
$Z\in\overline U^{\,\infty}$ for all such $Z$, contradicting
\eqref{gl:boundary}.

Suppose $u$ has a collision. Apply Proposition~\ref{prop:uniform}
at $u$ with $h=c$ and $W=\Hh$. The resulting uniform neighborhood
$B$ meets $U$, so $B\cap O_c\subset U$. By the observation
preceding Corollary~\ref{cor:replace}, we may shrink $B$ to exclude
collision-free local minima of action at most $c$. Every
$Z\in B\cap\mathcal K$ can then be approximated by points of
$B\cap O_c$. For a collision trajectory use
Theorem~\ref{thm:local}(1), and for a collision-free trajectory
use $A(Z)\le c$ and the absence of local minima. Thus
$B\cap\mathcal K\subset\overline U^{\,\infty}$, again
contradicting \eqref{gl:boundary}.

We now have $u\in\Omega$ and $A(u)=c$. By \eqref{gl:boundary},
we can choose sequences $Y_j\in U$ and
$Z_j\in\mathcal K\setminus\overline U^{\,\infty}$ converging uniformly
to $u$. Both have action at most $c$, so Lemma~\ref{lem:compact}
gives strong $H^1$ convergence. Since $\Omega$ is open in the uniform
topology, $Z_j\in\Omega$ for large $j$. The $H^1$ closure of $U$
lies in $\overline U^{\,\infty}$ and hence contains no $Z_j$.
Thus, with closures taken in $H^1$,
\[
 u\in\overline U\cap
      \overline{\bigl(\{Z\in\Omega:A(Z)\le c\}\setminus\overline U\bigr)} .
\]
The local argument of Lemma~\ref{lem:selection} applies on the open
set $\Omega$ and gives $DA(u)=0$, separation for every negative
direction and $\ind^-(u)\le1$.

Points of $U$ approach $u$ from below the critical level. To find
points above it, take a nonzero smooth variation $v$ supported in
an interval of length $\ell$ inside $(0,T)$. The potential Hessian
is bounded along $u$, so Poincar\'e's inequality gives
\[
 D^2A(u)[v,v]\ge \|\dot v\|_{L^2_m}^2-C\|v\|_{L^2_m}^2
       \ge(1-C\ell^2/\pi^2)\|\dot v\|_{L^2_m}^2 .
\]
For $\ell$ sufficiently small the right-hand side is positive.
Taylor's formula then gives $A(u+sv)>c$ for small nonzero $s$.
\end{proof}

\section{Relative choreographies for an odd number of equal masses}\label{sec:choreo}

We use the hypotheses of Theorem~\ref{thm:choreo}.
Write $k=(N-1)/2$ and take $k<\omega<k+1$. We shall use the
two circles of winding numbers $k$ and $k+1$ as endpoints of
the pass. To identify the path space, set $T=2\pi/N$,
$J(x,y,z)=(-y,x,0)$ and $R_z(\theta)=\exp(\theta J)$.
In the rotating frame the generating curve
$q\in H^1(\R/2\pi\Z,\R^3)$ satisfies
$\sum_{j=0}^{N-1}q(t+jT)=0$. In the inertial frame the positions
and the twist are given by
\[
 x_j(t)=R_z(-\omega t)q(t+jT),\qquad
 (gX)_j=R_z(-\omega T)x_{j+1},\qquad X=(x_0,\ldots,x_{N-1}),
\]
where we read the indices modulo $N$. The map $q\mapsto X|_{[0,T]}$
is a linear homeomorphism onto the twisted path space in the
center-of-mass frame. Indeed, the twist matches the endpoints of
the $N$ arcs $q(t+jT)=R_z(\omega t)x_j(t)$, $0\le t\le T$, which
together recover $q$. In terms of this single curve the action
over $[0,T]$ is
\[
 A_\omega(q)=\frac12\int_0^{2\pi}
 \left(|\dot q-\omega Jq|^2+\sum_{j=1}^{N-1}
                 |q(t)-q(t+jT)|^{-\alpha}\right)\dd t .
\]
A vector fixed by $g$ is fixed by $g^N$, which rotates each component
through $-2\pi\omega$. Since $\omega\notin\Z$, all its components
are vertical. The twist makes them equal and the center-of-mass
constraint makes their sum zero. Thus $g-I$ is invertible on $E$,
and \eqref{gcontrol} bounds every action sublevel in $H^1$.

Identify the horizontal plane with $\C$. For any winding number
$l$ coprime to $N$, write
\[
 \delta=\omega-l,\qquad D_{p,j}=1-e^{\ii pjT},\qquad
 \rho_{p,j}=|D_{p,j}|,\qquad
 S=\sum_{j=1}^{N-1}\rho_{1,j}^{-\alpha},\qquad
 \phi_p=\frac1S\sum_{j=1}^{N-1}\frac{\rho_{p,j}^2}{\rho_{l,j}^{\alpha+2}} .
\]
As $j$ varies, the lengths $\rho_{l,j}$ are a permutation of the
$\rho_{1,j}$. In particular $\phi_l=1$, and the action of
$(Re^{\ii lt},0)$ is $\pi(\delta^2R^2+SR^{-\alpha})$.
By Fourier orthogonality only the real part of the horizontal
coefficient at frequency $l$ enters the first variation. It
therefore suffices to differentiate with respect to $R$. This gives
the critical circle $q_l=(R_le^{\ii lt},0)$ and its phase orbit
\[
 R_l^{\alpha+2}=\frac{\alpha S}{2\delta^2},\qquad
 M_l=\{(R_l e^{\ii(lt+\varphi)},0):\varphi\in\R/2\pi\Z\}.
\]

The same chord lengths will control both parts of the second
variation. By the rearrangement inequality, $S\phi_1$ is smallest
when each $\rho_{1,j}^2$ is paired with $\rho_{1,j}^{-\alpha-2}$.
This minimum is $S$, so $\phi_1\ge1$. The bound
$\rho_{m,j}\le |m|\rho_{1,j}$ also gives $\phi_m\le m^2\phi_1$.

For the two winding numbers $l=k,k+1$ used by Sakaguchi~\cite{S},
we have $2l=N\pm1$. Both are coprime to $N$ and give the same
lengths $\rho_{l,j}$. Write $\Phi$ for their common value of
$\phi_1$. Since
$\rho_{1,j}=\rho_{2l,j}=2\rho_{l,j}|\cos(lj\pi/N)|<2\rho_{l,j}$,
we have $1\le\Phi<4$. We can therefore choose $\omega$ in the
open interval
\[
             |\omega-N/2|<\Phi^{-1/2}-1/2 .
\]
Throughout this interval $k<\omega<k+1$ and $\delta^2\Phi<1$
for both circles.

\begin{lemma}\label{lem:hessian}%
\bookmark[level=2,dest=theorem.\thetheorem]{Lemma \thetheorem. The second variation at a circle}
Fix $\omega$ in this interval. For $l=k,k+1$ the Hessian of
$A_\omega$ is uniformly positive on the $H^1$ normal spaces
along $M_l$. For every other $l$ coprime to $N$, the Hessian
at $q_l$ is negative definite on the vertical variations spanned
by $\cos t$ and $\sin t$.
\end{lemma}

\begin{proof}
Set $H=D^2A_\omega(q_l)/(2\pi)$. Reflection in the horizontal
plane fixes $q_l$ and preserves $A_\omega$, so the horizontal
and vertical variations decouple. The center-of-mass constraint
sets the Fourier coefficients at frequencies in $N\Z$ equal to
zero. For a real vertical variation $z(t)=\sum_p z_p e^{\ii pt}$
and any $l$ coprime to $N$, differentiation gives
\[
 H[z,z]=\sum_p(p^2-\delta^2\phi_p)|z_p|^2
       \ge(1-\delta^2\phi_1)\sum_p p^2|z_p|^2 .
\]
For $l=k,k+1$ the right-hand side controls $\|z\|_{H^1}^2$.
For every other $l$ coprime to $N$, we have $|\delta|>1$ and
$\phi_1\ge1$, so the coefficients at $p=\pm1$ are negative.

Now fix $l=k$ or $k+1$. For a horizontal variation
$\eta(t)=\sum_p\eta_p e^{\ii pt}$, express the displacement of
each chord in coordinates with real axis along the chord,
\[
 w_j=e^{-\ii lt}\frac{\overline{D_{l,j}}}{\rho_{l,j}}
                       \bigl(\eta(t)-\eta(t+jT)\bigr).
\]
In these coordinates the angular factor in the potential Hessian
has the lower bound
\[
 (\alpha+2)(\operatorname{Re}w_j)^2-|w_j|^2
 =\operatorname{Re}(w_j^2)+\alpha(\operatorname{Re}w_j)^2
 \ge\operatorname{Re}(w_j^2).
\]
Denote the time average by $\langle\cdot\rangle$. Substitution of
$\alpha/(2R_l^{\alpha+2})=\delta^2/S$ gives
\[
 H[\eta,\eta]\ge \sum_p(p-\omega)^2|\eta_p|^2+
 \frac{\delta^2}{S}\sum_{j=1}^{N-1}
 \frac{\operatorname{Re}\langle w_j^2\rangle}{\rho_{l,j}^{\alpha+2}} .
\]
Because of the factor $e^{-\ii lt}$ in $w_j$, only pairs of
frequencies with sum $2l$ contribute to the average. By the chord identity
\[
 \frac{\overline{D_{l,j}}^{\,2}D_{l-m,j}D_{l+m,j}}{\rho_{l,j}^2}
 =\rho_{l,j}^2-\rho_{m,j}^2,
\]
the contribution of mode $l$ to the lower bound is
$2\delta^2(\operatorname{Re}\eta_l)^2$. For each $m\ge1$ the
coefficients $u=\eta_{l-m}$ and $v=\eta_{l+m}$ contribute
\[
 E_m+2\delta^2(1-\phi_m)\operatorname{Re}(uv),\qquad
 E_m=(m+\delta)^2|u|^2+(m-\delta)^2|v|^2 .
\]
To estimate the mixed term, observe that $1+|1-\phi_m|\le m^2\Phi$.
For $\phi_m\ge1$ this is the chord bound $\phi_m\le m^2\Phi$.
For $\phi_m<1$ the left side is at most $2$ and $m\ge2$, since
$\phi_1=\Phi\ge1$. Hence
\[
 |1-\phi_m|\le m^2\Phi-1<\Phi(m^2-\delta^2),\qquad
 E_m\ge2(m^2-\delta^2)|uv|.
\]
The mixed term has absolute value at most $\delta^2\Phi E_m$.
Summing over the pairs gives
\[
 H[\eta,\eta]\ge2\delta^2(\operatorname{Re}\eta_l)^2+
 (1-\delta^2\Phi)\sum_{p\ne l}(p-\omega)^2|\eta_p|^2 .
\]
The estimates extend from trigonometric polynomials to $H^1$ by
density. Since $\omega\notin\Z$, we have
$(p-\omega)^2\ge c_\omega(1+p^2)$ for all $p\in\Z$ with some
$c_\omega>0$. The bound controls every direction normal to the phase
orbit, whose tangent is spanned by $\ii e^{\ii lt}$. By rotation invariance the bound is uniform along $M_l$.
\end{proof}

\Needspace{5\baselineskip}
\pdfbookmark[2]{Proof of Theorem 1.3}{proof.thm:choreo}
\begin{proof}[Proof of Theorem~\ref{thm:choreo}]
By Proposition~\ref{prop:path} there is a path in $\Omega$ from
$q_k$ to $q_{k+1}$. Every such path leaves a small tube about
$M_k$ and enters one about $M_{k+1}$. By Lemma~\ref{lem:hessian}, the quadratic
lower bound in Section~\ref{sec:intro} gives the strict mountain-pass inequality.
Since the action sublevels are bounded in $H^1$ and
$0<\alpha\le1=d-2$, Theorem~\ref{thm:pass} gives a collision-free
saddle of Morse index at most one.

Suppose the saddle gives a relative equilibrium in the inertial
frame. Homogeneity of the potential rules out a static configuration.
All axial coordinates are constant. A body of maximal axial
coordinate would experience a strictly negative axial force if
any other body lay lower. Thus all bodies lie in a plane normal
to the axis, and this plane contains the center of mass. The
angular momentum $L$ is nonzero and parallel to the axis.
Conservation of angular momentum and the twist give
$L=R_z(-\omega T)L$, so the axis is vertical.

It follows that $q(t)=R_z(\omega t)x_0(t)$ traces a horizontal
circle with integer winding number $l$. Its $N$ translates are
distinct, so $\gcd(l,N)=1$, and the radial equation gives $q\in M_l$.
The action of the saddle exceeds the values on $M_k$ and $M_{k+1}$.
For every other $l$, Lemma~\ref{lem:hessian} gives a negative
plane of vertical variations at $q_l$ and hence, by rotation,
at every point of $M_l$. This contradicts the index bound.

At $\omega=N/2$ the twist includes a half-turn. After two steps
we have $x_j(t+2T)=x_{j+2}(t)$. As $N$ is odd, multiplication by
two permutes the labels modulo $N$. With
$\widetilde x_r=x_{2r\bmod N}$ we obtain
$\widetilde x_r(t+4\pi/N)=\widetilde x_{r+1}(t)$, and iterating $N$ times gives the period $4\pi$.
\end{proof}

\appendix
\section{Failure of the local connection property in the plane}\label{app:plane}

In the planar Kepler problem a collision arc admits two nearby
competitors of lower action in different homotopy classes.
In relative coordinates take
\[
 A(x)=\int_{-\tau}^{\tau}
 \left(\frac12|\dot x|^2+\frac1{|x|}\right)\dd t,\qquad
 \tau=\frac{\sqrt2}{3},\qquad x(-\tau)=-e_1,\quad x(\tau)=e_1 .
\]
Choose $\varphi\in C_c^\infty((-\tau,\tau),[0,1])$ equal to one
near zero. Consider the rectilinear collision arc $x_0$ and its
transverse perturbations
\[
 x_0(t)=\operatorname{sgn}(t)(|t|/\tau)^{2/3}e_1,\qquad
 x_s(t)=x_0(t)+s\varphi(t)e_2 .
\]
Along any collision trajectory of finite action, the radius $r=|x|$
goes from one to zero and back to one. The arithmetic--geometric
mean inequality and $|\dot r|\le|\dot x|$ give
\[
 A(x)\ge\int_{-\tau}^{\tau}\sqrt{2/r}\,|\dot r|\dd t
       \ge 2\int_0^1\sqrt{2/r}\dd r=4\sqrt2=A(x_0).
\]
To justify the second inequality, split the time interval at a
collision, apply the chain rule on each side with the weight
$\sqrt{2/(r+\epsilon)}$ and let $\epsilon\downarrow0$. The radius
$r_0=|x_0|$ satisfies $\dot r_0^2=2/r_0$ away from the collision,
so $x_0$ attains equality.

For $s\ne0$ the radius increases wherever $\varphi>0$ and stays
unchanged elsewhere. For small $|s|$ the interval where $r_0\le|s|/2$
has length $2\tau(|s|/2)^{3/2}$ and lies where $\varphi=1$.
There the potential decreases by at least $1/|s|$ almost everywhere.
The kinetic cost is quadratic in $s$ by orthogonality. Hence
\[
 A(x_s)-A(x_0)\le\tfrac12s^2\int_{-\tau}^{\tau}|\dot\varphi|^2\dd t
                     -\frac{\tau}{\sqrt2}|s|^{1/2}<0 .
\]

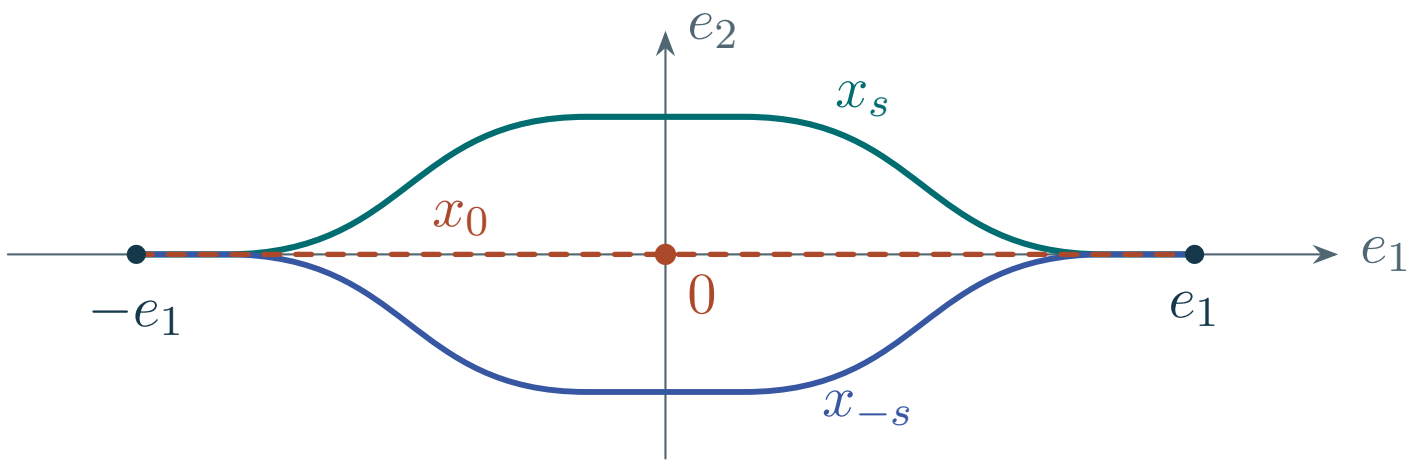
\begin{figure}[htbp]
\centering
\begin{tikzpicture}[std,x=1cm,y=1cm]
 \draw[dim,->](-4.35,0)--(4.45,0)node[right]{$e_1$};
 \draw[dim,->](0,-1.35)--(0,1.48)node[right]{$e_2$};
 \draw[one](-3.5,0)--(-2.9,0) .. controls (-1.7,0) and (-1.7,.91) ..
 (-.52,.91)--(.52,.91) .. controls (1.7,.91) and (1.7,0) .. (2.9,0)--(3.5,0);
 \draw[two](-3.5,0)--(-2.9,0) .. controls (-1.7,0) and (-1.7,-.91) ..
 (-.52,-.91)--(.52,-.91) .. controls (1.7,-.91) and (1.7,0) .. (2.9,0)--(3.5,0);
 \draw[three,dashed](-3.5,0)--(3.5,0);
 \foreach \x/\lab in {-3.5/-e_1,3.5/e_1}
    \fill[ink](\x,0)circle(1.8pt)node[below=3pt]{$\lab$};
 \fill[rust](0,0)circle(2pt)node[below right]{$0$};
 \node[teal] at (1.31,1.03){$x_s$};
 \node[blue] at (1.34,-1.03){$x_{-s}$};
 \node[rust] at (-1.35,.24){$x_0$};
\end{tikzpicture}
\caption{The arcs $x_s$ and $x_{-s}$ pass on opposite sides of the
collision for $s>0$. In space a half-turn about the $e_1$-axis joins
them at constant action.}
\label{app:planar}
\end{figure}

For $s>0$ the closed curve obtained by following $x_s$ and
returning along $x_{-s}$ has winding number $-1$ about the origin
(Figure~\ref{app:planar}). A homotopy between the two arcs in the
punctured plane with endpoints fixed would give winding number zero.
Thus the arcs approach $x_0$ in $H^1$ from below its action level
and belong to distinct path components of the collision-free space.
This proves the failure of Theorem~\ref{thm:local}(2) in the plane.

If we allow collisions, every joining path has height at least
$4\sqrt2$. For small $s>0$, varying the parameter from $s$ to $-s$
realizes this value at $x_0$.

\newpage
\section*{Acknowledgments}
This manuscript was prepared and revised with the assistance of AI tools for proof analysis, mathematical exposition, language editing, and typesetting. The author takes full responsibility for the content and welcomes comments and corrections.

\Needspace{10\baselineskip}

\end{document}